\documentclass[pdflatex,sn-mathphys-num]{sn-jnl}
\usepackage{amsmath,amssymb,bm,graphicx,booktabs,tabularx,array,xcolor}
\newcolumntype{Y}{>{\raggedright\arraybackslash}X}

\newcommand{\dd}{\mathrm{d}}
\newcommand{\norm}[1]{\left\lVert #1\right\rVert}

\def\striprows{%
L1 & X-first & 20.803 & 22.302 & 3.1161 & \(4.9\times10^{-12}\) \\
L1 & Y-first & 43.056 & 12.581 & 2.7923 & \(6.2\times10^{-12}\) \\
L2 & X-first & 9.191 & 18.337 & 2.8658 & \(1.2\times10^{-13}\) \\
L2 & Y-first & 30.522 & 8.875 & 2.5797 & \(2.3\times10^{-13}\) \\%
}

\def\wallrows{%
base & 1 & 0.1 & 1 & 1516.3 & 852.7 & 0.49268 \\
time2 & 1 & \textbf{0.05} & 1 & 1437.6 & 857.3 & 0.49241 \\
space2 & \textbf{0.5} & 0.1 & 1 & 1462.1 & 851.1 & 0.49868 \\
both2 & \textbf{0.5} & \textbf{0.05} & 1 & 1379.9 & 855.5 & 0.48620 \\
stride4 & 1 & 0.1 & \textbf{4} & 1516.3 & 852.7 & 0.53626 \\%
}

\def\gradientrows{%
12 $\times$ 6 & \(7\times10^{-9}\) & 1.99995--2.00003 & 6 \\
24 $\times$ 12 & \(6\times10^{-9}\) & 1.99991--2.00006 & 11 \\%
}

\def\elasticrows{%
8 & 2.0324 & 4.2705 & 4.5812 & 6.7486 \\
16 & 0.5075 & 1.0387 & 1.1493 & 1.5744 \\
32 & 0.1270 & 0.2580 & 0.2881 & 0.3873 \\
64 & 0.0317 & 0.0644 & 0.0721 & 0.0965 \\%
}

\def\designrows{%
small & tight & 0.5000 & 0.12333 & 0.15043 & 18.01 & fail \\
small & warm & 0.5000 & 0.12333 & 0.15043 & 18.01 & fail \\
small & inexact & 0.5000 & 0.12308 & 0.15043 & 18.18 & fail \\
standard & tight & 0.5000 & 0.18719 & 0.21902 & 14.53 & fail \\
standard & warm & 0.5000 & 0.18719 & 0.21902 & 14.53 & fail \\
standard & inexact & 0.5000 & 0.19335 & 0.21902 & 11.72 & fail \\%
}

\def\ptworows{%
4 & 0.5115 & 0.9436 \\
8 & 0.0787 & 0.1073 \\
16 & 0.0076 & 0.0103 \\
32 & 0.0013 & 0.0019 \\%
}

\def\fenicsxrows{%
Square & P1 & 1.2e-01\,F & 9.8e-03\,P & 2.6e-03\,P & 6.6e-04\,P & 1.9e-01\,F & 3.0e-02\,F & 7.9e-03\,P & 2.0e-03\,P \\
Square & P2 & 3.0e-03\,P & 3.1e-04\,P & 2.0e-05\,P & 1.3e-06\,P & 7.0e-03\,P & 6.9e-04\,P & 4.7e-05\,P & 3.0e-06\,P \\
Annuli & P1 & 2.5e-03\,P & 6.3e-04\,P & 1.6e-04\,P & 3.9e-05\,P & 2.5e-03\,P & 6.3e-04\,P & 1.6e-04\,P & 3.9e-05\,P \\
Annuli & P2 & 1.1e-05\,P & 7.1e-07\,P & 4.5e-08\,P & 2.8e-09\,P & 1.1e-05\,P & 7.1e-07\,P & 4.5e-08\,P & 2.8e-09\,P \\%
}

\def\fcountrows{%
Annuli & 3 & 2 & 6 & 6 F & -- \\
Strip & 3 & 2 & 6 & 6 F & -- \\
Wall & 4 & 1 & 4 & 2 F, 2 P & mechanical: 4 W \\
Gradient & 4 & 1 & 4 & 4 F & -- \\
Design & 5 & 1 & 5 & 2 F, 3 P & -- \\
Elastic square & 4 & 1 & 4 & 4 F & continuum: 1 F, 3 P \\
\midrule
Total & 23 &  & 29 & 24 F, 5 P &  \\%
}

\def\fannulirows{%
R0 & Defect-free control & 0 P / 0 P & 0.02 P / 0.02 P & P / P & P / P \\
R1 & Active set switched one station late & 91.19 F / 0 P & 97.59 F / 47.84 F & F / F & F / F \\
R2 & Separation only below $-5$ MPa & 0 P / 0 P & 1.46 F / 3.56 F & F / F & F / F \\
R3 & Plane strain instead of plane stress & 0 P / 0 P & 116 F / 118 F & P / P & F / F \\%
}

\def\fstriprows{%
S0 & Control & $\sim$0 P / $\sim$0 P & $\sim$0 P / $\sim$0 P & $\sim$0 P / $\sim$0 P & P / P \\
S1 & Backstress rate $\times\tfrac32$ & 0.60 P / 0.05 P & 9.81 F / 3.86 F & 1.43 F / 1.30 F & F / F \\
S2 & $\dot\kappa$ rate $\times\sqrt{3/2}$ & 0.14 P / 0.01 P & 3.67 F / 1.63 F & 0.41 P / 0.39 P & F / F \\
S3 & $H_i\leftrightarrow H_k$ & 0.003 P / $\sim$0 P & 26.39 F / 11.28 F & 1.74 F / 1.67 F & F / F \\
S4 & Continuum tangent & $\sim$0 P / $\sim$0 P & $\sim$0 P / $\sim$0 P & $\sim$0 P / $\sim$0 P & P / P \\%
}

\def\fprosrows{%
P0 & Control & $\sim$0 P / $\sim$0 P & $\sim$0 P / $\sim$0 P & $\sim$0 P / $\sim$0 P & P / P \\
P1 & $\bm\beta$ zeroed if elastic & $\sim$0 P / $\sim$0 P & 53.10 F / 14.23 F & 1.75 F / 1.60 F & F / F \\
P2 & $\dot\kappa$ rate $\times\sqrt{3/2}$ & 0.13 P / 0.05 P & 6.68 F / 1.97 F & 0.44 P / 0.43 P & F / F \\%
}

\def\fgradrows{%
G0 & Defect-free control & 0.81 P & $\sim$0 / $\sim$0 / $\sim$0 & P \\
G1 & $W$ instead of $W^\top$ & 19.75 F & 7.72 / 4.14 / 18.79 & F \\
G2 & Internal-state adjoint dropped & 78.70 F & 12.59 / 78.83 / 3.41 & F \\
G3 & Rectangle-rule objective & 35.15 F & 35.39 / 4.21 / 20.14 & F \\
G4 & Backstress adjoint dropped & 2.64 F & 1.40 / 2.02 / 0.83 & F \\%
}

\def\fbaserows{%
Dev. & tight (small) & \texttt{05a383ac} & 0.12333 & 0 P & 18.01 F \\
Dev. & warm (small) & \texttt{09370c16} & 0.12333 & $\sim$0 P & 18.01 F \\
Dev. & inexact (small) & \texttt{e3acd181} & 0.12308 & 0.21 P & 18.18 F \\
Dev. & tight & \texttt{c4e85e95} & 0.18719 & 0 P & 14.53 F \\
Dev. & warm & \texttt{3a7ad222} & 0.18719 & $\sim$0 P & 14.53 F \\
Dev. & inexact & \texttt{7ebaf7bb} & 0.19335 & 0 P & 11.72 F \\
12-upd. & D0 & \texttt{c4e85e95} & 0.18719 & 0 P & 14.53 F \\
12-upd. & D1 & \texttt{700d2fba} & 0.05876 & 68.61 F & 73.17 F \\
12-upd. & D2 & \texttt{9de23e01} & 0.19280 & 0 P & 11.97 F \\
12-upd. & D3 & \texttt{dddb66d7} & 0.15574 & 16.80 F & 28.89 F \\
12-upd. & D4 & \texttt{2c870398} & 0.18828 & 0 P & 14.03 F \\
12-upd. & D5 & \texttt{7b6aff62} & 0.19135 & 0 P & 12.63 F \\
Cont. & D0 & \texttt{f3bd849c} & 0.21900 & 0 P & 0.008 P \\
Cont. & D1 & \texttt{700d2fba} & 0.05876 & 68.61 F & 73.17 F \\
Cont. & D2 & \texttt{ada333a9} & 0.21802 & 0 P & 0.45 P \\
Cont. & D3 & \texttt{33c38aca} & 0.17425 & 6.92 F & 20.44 F \\
Cont. & D4 & \texttt{6e61da92} & 0.21883 & 0 P & 0.08 P \\
Cont. & D5 & \texttt{8d80a7b6} & 0.21870 & 0 P & 0.14 P \\%
}

\def\fwerows{%
W0 & Defect-free control & 0 & $\sim$0 P & W \\
W1 & New mass at nodal temperature & +0.13 & 4.38 F & W \\
W2 & Activation at source centre & +0.50 & 27.56 F & W \\
W3 & Annealing reset omitted & +14.12 & $\sim$0 P & W \\
W4 & Born stress-free, undeformed & +0.03 & $\sim$0 P & W \\
E0 & Defect-free control & -- & 0.39 P & $\sim$0 P \\
E1 & Cell modulus at centroid & -- & 0.18 P & 0.21 F$^{r}$ \\
E2 & Consistent load vector & -- & 0.28 P & 0.16 F$^{r}$ \\
E3 & Body force without $\nabla E$ & -- & 26.84 F & 26.83 F$^{r}$ \\
E4 & CG stopped at $10^{-4}$ & -- & 0.39 P & 0.002 F$^{r}$ \\%
}

\def\swallrows{%
1 & 1.000 & 620 & 2331 & 0.49268 & 0.49241 & 0.56223 & 0.57570 & 14.12 & 1516.3 \\
2 & 0.500 & 4960 & 16734 & 0.49868 & 0.48620 & 0.58396 & 0.59496 & 17.10 & 1462.1 \\
3 & 0.333 & 16740 & 54369 & 0.49576 & -- & 0.58480 & -- & 17.96 & 1458.7 \\
4 & 0.250 & 39680 & 126396 & 0.49633 & -- & 0.58405 & -- & 17.67 & 1457.6 \\%
}

\def\sstriprows{%
X-first & 6 & 3$\times$2 & 0.2222 & 20.80 & 22.30 & 391.9 & 45.1 & 3.1161 \\
X-first & 6 & 6$\times$4 & 0.2222 & 14.26 & 17.93 & 378.8 & 29.0 & 3.1115 \\
X-first & 6 & 12$\times$8 & 0.2222 & 12.08 & 17.04 & 374.0 & 24.0 & 3.1315 \\
X-first & 12 & 3$\times$2 & 0.2153 & 7.28 & 21.03 & 340.0 & 39.1 & 3.3301 \\
X-first & 12 & 6$\times$4 & 0.2153 & $-$0.02 & 17.70 & 325.9 & 25.1 & 3.3537 \\
X-first & 24 & 3$\times$2 & 0.2153 & $-$1.37 & 21.44 & 304.1 & 38.2 & 3.6127 \\
Y-first & 6 & 3$\times$2 & 0.2222 & 43.06 & 12.58 & 386.1 & 55.0 & 2.7923 \\
Y-first & 6 & 6$\times$4 & 0.2222 & 35.81 & 10.12 & 374.6 & 38.7 & 2.6891 \\
Y-first & 6 & 12$\times$8 & 0.2222 & 34.59 & 9.44 & 370.5 & 33.8 & 2.6827 \\
Y-first & 12 & 3$\times$2 & 0.2153 & 29.92 & 11.10 & 333.8 & 49.6 & 2.9889 \\
Y-first & 12 & 6$\times$4 & 0.2153 & 22.07 & 9.74 & 321.4 & 35.6 & 2.8984 \\
Y-first & 24 & 3$\times$2 & 0.2153 & 21.70 & 11.41 & 297.7 & 49.2 & 3.2372 \\%
}

\def\ssigrows{%
S1 & X-first & 0.60 & 9.81 & 0.52 & 1.43 & 0.92 & 112$\times$ & 0.77 & 1.64 \\
S1 & Y-first & 0.05 & 3.86 & 0.43 & 1.30 & 0.14 & 9.43 & 0.65 & 1.50 \\
S2 & X-first & 0.14 & 3.67 & 0.29 & 0.41 & 0.21 & 44$\times$ & 0.52 & 0.75 \\
S2 & Y-first & 0.01 & 1.63 & 0.27 & 0.39 & 0.03 & 3.91 & 0.43 & 0.51 \\
S3 & X-first & $<$0.01 & 26.39 & 1.40 & 1.74 & 0.16 & 310$\times$ & 2.23 & 3.20 \\
S3 & Y-first & $<$0.01 & 11.28 & 1.48 & 1.67 & $<$0.01 & 27.21 & 2.18 & 2.47 \\
$\bm\beta$ reset & X-first & 0 & 27.32 & 1.45 & 1.67 & 0 & 331$\times$ & 2.28 & 2.94 \\
$\bm\beta$ reset & Y-first & 0 & 11.37 & 1.43 & 1.68 & 0 & 27.42 & 2.18 & 2.44 \\%
}

\def\zenodoDOI{10.5281/zenodo.25698131}
\begin{document}
\title[Observables that reveal implementation errors]{Which observables reveal implementation errors in computational solid mechanics? Five reference problems and a fault-injection study}
\author*[1]{\fnm{Shuvodeep} \sur{De}}\email{vvg26@txstate.edu}
\affil*[1]{\orgdiv{Ingram School of Engineering}, \orgname{Texas State University}, \orgaddress{\city{San Marcos}, \postcode{78666}, \state{TX}, \country{USA}}}
\abstract{Code verification often rests on agreement of one final quantity with a reference. We ask which observables reveal implementation errors in history-dependent solid mechanics by applying competing checks to deliberately perturbed solvers. Five reference problems are released with an executable scorer: thermally driven annuli with an analytical contact history, a two-scale elastoplastic strip loaded along two paths to one displacement, a deposited wall with element activation and release, an elastoplastic cantilever design with its adjoint, and a manufactured elastic control. Nineteen seeded defects produced 29 defective submissions, of which 24 failed and five passed. Five of six defective annulus submissions reproduced the final exterior displacement exactly, because the response is reversible and ends with an open interface, yet all six failed the pressure and gap histories. Exchanging the isotropic and kinematic hardening moduli changed the strip reactions at the end of the first monotonic leg by less than \(3\times10^{-5}\), but the end-of-path reactions by 11--26\%. A full-history norm passed a wrong hardening rate that the end reactions exposed, and did so again in a test whose predictions were recorded beforehand. Three defective gradients still produced designs within 0.5\% of the best-known objective, which a design-quality check correctly accepts and a derivative check rejects. In the wall, omitting annealing changed the computed released deflection by 14--18\% on four meshes, which no qualified reference can yet judge, whereas a wrong birth configuration changed it by only 0.03\% because annealing removed almost all of the error.}
\maketitle

\section{Introduction}\label{sec:intro}
Finite-element simulations of history-dependent solid mechanics increasingly inform decisions in structural design and manufacturing: contact and interference fits in assemblies, the elastoplastic response of heterogeneous materials, residual stress and distortion in additively manufactured parts, and gradient-based design of structures that yield. Before such a simulation can be trusted, two questions must be answered separately \cite{Oberkampf2004,Roache2002}. Validation asks whether the mathematical model represents the physical system. Code verification, the subject of this paper, asks whether the software solves the stated model correctly. Its established tools are order-of-accuracy studies with manufactured or exact solutions \cite{Roache2002,Roy2005Review} and comparison with published benchmark values, usually a displacement, a load or an objective at the end of a calculation.

In linear elasticity the solution does not depend on how the load was applied, so that the loading history offers nothing further to compare. Problems with changing contact, plasticity or a changing domain are different. Their solution passes through a sequence of intermediate states, and with plasticity or a changing domain the final state depends on that sequence. A quantity evaluated at the end can nevertheless be insensitive to errors made along the way. Two problems studied in this paper illustrate the point. In the first, two concentric elastic rings separated by a small clearance are heated so that they come into contact, separate and touch again, and are finally returned to ambient temperature, where the interface is open and the exact exterior displacement is zero. Because the elastic response at each temperature state is reversible, a code that identifies the final contact state correctly returns this value whatever errors it made in the contact pressure or gap at intermediate states. In the second, a two-scale elastoplastic strip is driven along two different displacement paths to the same final displacement. The paths leave different plastic states and therefore different reactions, while an error in the hardening law that acts only under nonproportional or reversed loading leaves a monotonic test unchanged.

We call such an error \emph{endpoint-blind}: a comparison at the end of the calculation does not see it. More precisely, let \(q\) be the final quantity that is compared with its reference, and let \(z(t)\) be any other quantity that the governing equations determine, such as a contact pressure at an earlier load step or a stored plastic variable. With an overbar for the correct solution, \(s_q\) and \(s_z\) for reference magnitudes and \(\varepsilon\) for the tolerance, an implementation error is endpoint-blind when
\[
 \frac{|q-\bar q|}{s_q}\leq\varepsilon
 \qquad\text{but}\qquad
 \max_t\frac{\norm{z(t)-\bar z(t)}}{s_z}>\varepsilon .
\]
The first condition says that the error passes the final comparison; the second says that the solution is nevertheless wrong somewhere else. In the ring problem, for example, a solver that mistakenly assumes plane strain instead of plane stress changes the pressure history by more than 100\% and the gap history by 12--13\%, yet returns the final displacement exactly (Sect.~\ref{sec:fannuli}). An engineer who used the computed contact pressure to assess the joint would be misled, although the final check had been passed.

Two features of this definition matter in what follows. First, endpoint blindness is not a property of the error alone; it depends on the problem, the loading path and the quantity compared. One contact error studied here is revealed by the final displacement when the inner ring is heated and is invisible to the same check when the sleeve is heated as well. Second, the error is not harmless. It does not affect the one number that was checked, but it can affect every other number that the code reports, and it may affect the final number too as soon as the loading path changes.

A second difficulty concerns the references themselves. For some quantities an exact solution exists: the contact history of the rings follows in closed form from the Lam\'e solution. For others the best available reference is the agreement of two independently written programs on an identical discretization, as for the temperatures in a model of layer-by-layer deposition. For still others, such as the deflection of the deposited part after its release from the fixture, no qualified reference exists. The deflection results from material that is added, heated, annealed and plastically deformed while its strength changes with temperature, and that is then partly unclamped; no closed-form solution is known to us for this sequence, and we do not yet have a second, independently written program that computes it. A laboratory measurement would not fill the gap, because it would test the physical model and the code together rather than the code alone.

These differences affect what a benchmark may conclude. Agreement with an exact solution shows that a result is accurate. Agreement with a second program shows only that two programs give the same answer. Where there is no reliable reference, neither ``pass'' nor ``fail'' is justified. A benchmark should therefore state, for each quantity, what kind of reference is used and what agreement with it proves, and it should give no verdict when the reference is not good enough to support one.

This paper addresses both difficulties. Its central question is which observables, sampled at which stage of the loading and compared in which way, reveal implementation errors in history-dependent solid mechanics. We answer it with five reference problems: thermally driven annuli with an exact contact history; the two-scale strip; a two-layer deposited wall with element activation and partial release; an elastoplastic cantilever design problem with its adjoint gradient; and a smooth elastic square with a manufactured solution, which serves as a control. The problems are released with an executable scorer that issues one of four verdicts (pass, fail, unresolved or withheld) according to the quality of each reference. We then introduce deliberate errors into otherwise correct solvers and record which checks detect each error and which miss it. This fault-injection approach, borrowed from software testing \cite{JiaHarman2011}, turns the question of which checks are informative into a measurement.

The paper is organized as follows. Section~\ref{sec:agreement} defines the comparison rules and the four verdicts. Sections~\ref{sec:ring}--\ref{sec:square} describe the five problems and their references, and Sect.~\ref{sec:fenicsx} compares them with programs built on the external finite-element library DOLFINx. Section~\ref{sec:faults} reports the fault-injection study problem by problem and summarizes what each check can and cannot detect. Section~\ref{sec:end} discusses reproducibility and limitations, states the conclusions and outlines the steps toward a community reference suite. Appendix~\ref{secA1} reports a supplementary mesh-refinement study of the wall and the strip.

\subsection{Related work and contributions}
This study draws on four bodies of work that have developed largely separately: the deliberate introduction of errors to test a verification procedure, the verification of contact and plasticity calculations, the design of benchmark suites, and the recent use of benchmarks to grade finite-element programs written by artificial intelligence. The following subsections review each in turn and identify what it leaves open. The last one states the contributions of this paper.

\subsubsection{Seeded defects in verification}
Testing a verification procedure by planting mistakes is not new. Salari and Knupp ran 21 blind tests on a manufactured-solution order-of-accuracy procedure: of 20 seeded mistakes, it detected all ten that affected the order of accuracy, plus a static and a divergence mistake, and missed the efficiency mistake and all seven ``formal'' ones \cite{SalariKnupp,Knupp2002Verification}. Hook and Kelly brought mutation testing to scientific software and found that a few well-designed tests and tighter tolerances catch most mutants \cite{Hook2009MST,Hook2009Trust,Kelly2011Random}, and Wu and Mitchell assessed numerical-algorithm implementations by the accuracy of their mutants \cite{Wu2019Mutant}. In software engineering this practice is known as mutation testing, and Jia and Harman provide a comprehensive survey of its theory, techniques and applications \cite{JiaHarman2011}. These studies probed order-of-accuracy tests on smooth problems or small numerical kernels. Here the seeded defects are contact-branch, plastic-memory, activation and adjoint errors in history-dependent solid mechanics, and every defective run is scored by several competing checks.

\subsubsection{Verification of history-dependent and contact mechanics}
Manufactured solutions are the standard tool for code verification \cite{Roache2002,Roy2005Review} and have been applied to elastostatics in a commercial solver \cite{Aycock2020}, but they are hard to apply to path-dependent constitutive laws. Responses include numerically manufactured solutions for elastoplasticity \cite{Chen2017MNMS}, the method of exact solutions for a superelastic model \cite{Aycock2024MES}, and material-point tests along prescribed strain paths, such as the NAFEMS material non-linear benchmarks \cite{NAFEMS_R0049,AnsysR049} and the code\_aster robustness tests on equivalent problems \cite{CodeAsterCOMP001}. For contact, NAFEMS publishes basic and advanced benchmarks \cite{NAFEMS_R0081,NAFEMS_R0094,AltairContact}, and manufactured solutions have been extended to large-deformation unilateral contact \cite{Chamberland2010Contact}. At the structural level, Zolochevsky et al.\ proposed benchmark creep and creep-damage tests with reference solutions for verifying finite-element results for materials with tension--compression asymmetry, and compared a commercial code with a user creep subroutine against them \cite{Zolochevsky2012}; this is the closest precedent for structural benchmarks aimed at implementations of a history-dependent material law. The strip applies such a test at a two-scale level and scores intermediate reactions as well as final ones, and the annuli score a contact state that changes several times along one history rather than a single contact configuration.

\subsubsection{Benchmark requirements and test suites}
Oberkampf and Trucano require that a strong-sense benchmark have a clear purpose, a precise definition, stated comparison procedures and defined acceptance criteria, all publicly documented \cite{Oberkampf2007Benchmarks,Oberkampf2008}. Several national laboratories maintain collections of such tests for their own codes: the Tri-Lab verification test suite \cite{Brock2006TriLab}, the ExactPack library of exact solutions \cite{Singleton2016ExactPack,Thrussell2023ExactPack} and the verification suite of Sierra/SolidMechanics, in which most tests are run every night and compared with analytical solutions \cite{SierraSM2020Verif}. The purpose of solving such problems numerically is not to obtain their solutions, which are already known, but to test the software. Analytical solutions exist only for simple geometries, materials and loads, whereas the code is needed for problems that have none. Because the correct answer to the simple problem is known, any discrepancy beyond the expected discretization error points to a fault in the code or in its use, and repeating the tests every night shows whether a recent change to the program has introduced one. Success on these problems is necessary for confidence in the harder ones, but not sufficient, since a simple problem may never activate the part of the code that contains the error.

Community comparisons such as the Sandia Fracture Challenge \cite{Boyce2014SFC} and AM-Bench \cite{AMBench,Levine2024AMBench} validate blind predictions against experiments, and the cardiac-mechanics benchmark established a verification consensus among eleven groups \cite{Land2015}. The wall problem provides a thermal verification reference for element activation and enthalpy at birth; its mechanical output, which depends on annealing and release, remains without a qualified reference (Sect.~\ref{sec:wall}).

\subsubsection{Benchmarks for solver code generated by language models}
Large language models, the technology behind current AI assistants, can now write finite-element programs from a description in plain English. Such a program may run without an error message and still solve the wrong problem, so several groups have built benchmarks to measure how often the generated code is correct. Four of them are closest to this work.

\emph{FEM-Bench} \cite{Mohammadzadeh2026FEMBench} contains 33 programming tasks at the level of a first graduate course, covering one- and two-dimensional finite elements and the matrix analysis of three-dimensional frames. The model writes a function, whose output is compared with that of a reference function. The model must also write tests for the function, and a test is accepted only if it passes the correct version and fails versions that contain deliberate mistakes. The best model solved 30 of the 33 tasks at least once in five attempts, and 26 in all five.

\emph{FEABench} \cite{Mudur2025FEABench} asks a model to operate a commercial multiphysics program, COMSOL, through its programming interface. It has 15 problems checked by hand and 200 extracted automatically from tutorials. Each problem asks for one target number, and the strictest score requires the computed value to lie within 10\% of it.

\emph{PDEAgent-Bench} \cite{Hang2026PDEAgentBench} is larger, with 645 problems from 11 families of partial differential equations, including linear elasticity, heat conduction, wave propagation and fluid flow, to be solved with three open-source finite-element libraries. A generated program must pass three tests in sequence: it must run, its solution field must be close enough to a reference field, and it must finish within a time limit.

\emph{ALL-FEM} \cite{Deotale2026ALLFEM} is primarily a system for writing finite-element programs, in which several cooperating language models, trained further on more than 1000 verified scripts, write, run and correct the code. Its 39 test problems cover solids, fluids and coupled physics, and include plasticity. Generated and reference solutions are compared in plots. A language model then lists the differences between the two programs and a person checks each one, so that a wrong modelling assumption can be caught even when the plots look the same. The best version solved 72\% of the problems.

These benchmarks ask how often a language model writes a correct program. The present paper asks the preceding question: which comparison would reveal that a program is incorrect? The two are connected, because a success rate is only as reliable as the check behind it. FEM-Bench and ALL-FEM already recognize this, the first by testing the tests against deliberate mistakes and the second by inspecting the code itself. Neither they nor the other two, however, set out to measure which computed quantities, at which stage of a loading history, expose an error in contact or plasticity. That information would help to design stronger automatic checks for generated solvers, for which inspection by a person does not scale.

\subsubsection{Contributions of this work}
The study is an experiment on verification checks, and its contributions are threefold.
\begin{enumerate}
\item \emph{A controlled comparison of checks.} We take a working solver, introduce one known mistake into it and run it. We then examine the output of this defective solver with several different checks and record which of them notice the mistake. Because the mistake is known in advance and only the check changes, any difference in outcome is due to the check. The checks compared are:
\begin{itemize}
\item for the annuli, the final displacement, the full histories of contact pressure and gap, and the physical requirement that contacting surfaces neither pull on each other nor overlap;
\item for the strip, the reaction forces part-way through the loading, at its end, and over the whole history;
\item for the cantilever, the performance of the design that the defective program finds, and the accuracy of its gradient at a prescribed design;
\item for the wall, the temperatures and the final deflection;
\item for the elastic square, agreement with the prescribed discrete calculation and agreement with the exact solution.
\end{itemize}
\item \emph{An executable benchmark contract.} The strong-sense benchmark requirements of Oberkampf and Trucano are implemented as a code-independent submission format and scorer whose verdicts depend on the provenance of each reference. A comparison with programs built on the DOLFINx library shows that the two analytical problems can be scored across independently developed implementations.
\item \emph{A test of the scoring rules themselves.} A benchmark can also be wrong, so we examined our own rules in the same way as the solvers.
\begin{itemize}
\item \emph{A mistake that the first rules missed.} An early version of the scorer accepted a strip calculation with an incorrect hardening rate. It measured the discrepancy over the whole loading history at once, so an error of 1.6--3.7\% in the final reaction forces was hidden by the much larger forces earlier in the history. The released version also checks the final forces separately, and it rejects this calculation.
\item \emph{A fresh test of the corrected rules.} Rejecting a mistake that prompted the correction proves little. We therefore chose a new mistake and an inclusion layout not used in the fault study, recorded in writing what we expected each check to report, and only then ran the calculation. All the predictions held. The released scorer rejected the new mistake, which the whole-history measure caught only narrowly. On the same layout that measure again missed the original mistake, and the separate check of the final forces again caught it.
\item \emph{A stricter standard for the designs.} Between the two versions we also replaced the reference design of the cantilever by a better one and gave the optimizer more iterations. To learn which change was responsible for the new verdicts, we scored the same stored designs against the old and the new reference. The new reference alone was enough: every design from the shorter optimization then failed, including the one produced by a correct solver.
\end{itemize}
\end{enumerate}
Table~\ref{tab:scope} lists the claim that each comparison supports. A separate manuscript by the author discusses algorithm and hardware co-design and proposes broad classes of mechanics workloads \cite{De2026review}; all data here are new and reproducible from the MechVerdict 1.0 release.

\subsection{How the five problems and their references were chosen}
The problems were selected purposively rather than drawn from an existing collection. Three questions guided the choice. What decision must a solver make during the calculation? Which observation could expose a wrong decision even if the final displacement looked plausible? What independent information would tell a reader which answer to trust? These questions follow the distinction between verifying a mathematical implementation and validating a physical prediction against observations \cite{Oberkampf2004}. Benchmark-design work also emphasizes isolating a phenomenon and documenting the accuracy of its reference solution \cite{Oberkampf2008}.

The five problems, and what is unique about each, are as follows.
\begin{enumerate}
\item \emph{Thermally driven annuli.} Two concentric elastic rings with a small clearance between them are heated and cooled so that they repeatedly touch and separate. This is the only contact problem in the set, and the only one with an exact solution at every step of a loading history.
\item \emph{Two-scale elastoplastic strip.} A strip in which every integration point carries its own model of the microstructure is stretched and sheared along two different paths to the same final displacement. This is the only two-scale problem. Because the final displacement is the same, for a given microstructure any difference between the final reactions of the two paths comes from the order of loading, that is, from the memory of the material.
\item \emph{Deposited wall.} Two layers of metal are deposited on a substrate by a moving heat source, cooled, and then partly released from their fixture. This is the only problem in which the body grows during the analysis and a support is later removed. It is also the only one that includes an output, the deflection after release, for which no reliable reference exists and no verdict is given.
\item \emph{Elastoplastic cantilever.} A limited amount of material is distributed within a beam so as to maximize the work done as its end is pushed down and partly returned. This is the only problem whose answer is a design rather than a response. It therefore raises two separate questions: how good the design is, and whether the gradient used to find it is correct.
\item \emph{Elastic square.} A clamped elastic square with spatially varying stiffness carries a load chosen so that the exact displacement is known everywhere. This is the only problem without contact, plasticity, material addition or a loading history. It serves as the control: a discrepancy found here cannot be attributed to those effects and should be resolved before the other problems are attempted.
\end{enumerate}
Table~\ref{tab:scope} lists the quantities compared in each problem, the reference used for each and what agreement with it establishes.

\begin{table}[tb]
\caption{Questions addressed by the release. A closed comparison uses the prescribed space and time discretization. A continuum (analytical) comparison accepts outputs from any discretization.}\label{tab:scope}
\footnotesize\begin{tabularx}{\linewidth}{@{}lYYY@{}}\toprule
Problem & Observables that can expose a discrepancy & Reference & What a pass establishes\\\midrule
Annuli & Pressure, gap and outer displacement through four contact changes; complementarity & Analytical continuum history & Agreement with the continuum solution\\
Two-scale strip & Both reaction histories, end reactions and boundary work on two paths & Two implementations, frozen increments & Reproduction of the discrete history\\
Deposited wall & Two probe temperature histories; released tip displacement & Two thermal assemblies; tip withheld & Reproduction of the discrete heat balance only\\
Design and gradient & Feasibility, reanalysed work; directional derivatives & Best-known design; forward perturbations & Work within tolerance of the best known; derivative along three directions\\
Elastic square & Nodal field and residual; displacement at 49 probes & Two Q1 assemblies; manufactured field & Closed: conformance. Continuum: accuracy\\\bottomrule
\end{tabularx}\end{table}

\section{Comparison rules and verdicts}\label{sec:agreement}
A benchmark works much like an examination. There is a question paper that is the same for everyone, an answer sheet, a set of model answers, an examiner and a marking scheme. This section describes each of these for the present benchmark, then explains how the difference between a computed result and a reference is measured and how that difference is turned into a verdict. No knowledge of the software is needed.

\subsection{Terms used in this paper}\label{sec:terms}
\begin{enumerate}
\item \emph{Case} (the question paper). A case is a complete statement of one problem: geometry, material constants, loading and the quantities to be reported, which we call \emph{observables}. Each case is stored in a small file, called a \emph{fixture}, so that every participant starts from exactly the same data instead of retyping values from a paper. The files use JSON (JavaScript Object Notation), a plain-text format in which each value is written next to its name. Part of the file for one ring case reads
\begin{verbatim}
   "case_id": "ring-sleeve-16",
   "radii_mm": [1.0, 2.0, 3.0],
   "clearance_mm": 0.004,
\end{verbatim}
We chose this format because a person can read it in any text editor and nearly every programming language can read it too. A solver may therefore be written in Fortran, C++, MATLAB, Python or any other language.

\item \emph{Digest} (the fingerprint of the question paper). A comparison is meaningful only if everyone has solved the same problem. A changed modulus or a missing load step in a data file is easy to overlook. Each fixture is therefore identified by a digest, a string of 64 characters computed from the contents of the file by a standard algorithm called SHA-256. The digest acts as a fingerprint: the same file always gives the same digest, and in practice any change to the file, even of a single character, gives a different one. A participant returns the digest of the case together with the results, and results that carry the wrong digest are rejected. The digest does not hide or encrypt anything; it only shows that the problem has not been altered.

\item \emph{Submission} (the answer sheet). A submission is the set of numbers that a program reports for one case, in stated physical units, for example the contact pressure in MPa at each temperature step. It is also a JSON file, and it names the case and the method used. Only the results are submitted, not the program, so commercial and confidential codes can take part.

\item \emph{Reference} (the model answer). A reference is the set of values with which a submission is compared. It may be an exact solution, the common result of two separately written programs, or the best result known so far. Each reference is stored with an estimate of its own uncertainty, because a model answer can also be imperfect.

\item \emph{Track} (the type of question). The same case can be used to ask two different questions, and the track states which one is meant.
\begin{itemize}
\item On the \emph{closed} track, the mesh, the numerical integration rule and the load steps are all prescribed. The question is: does the program reproduce this particular discrete calculation? Two correct programs should then agree almost exactly, so even a small mistake can be seen.
\item On the \emph{continuum} track, any mesh and any numerical method may be used. The question is: how close is the result to the exact solution of the governing equations? A correct program can fail here simply because its mesh is too coarse.
\end{itemize}
The wall has a \emph{thermal} track, which is a closed comparison restricted to the temperatures, because only these have a reference.

\item \emph{Scorer} (the examiner). The scorer is the program that compares a submission with the reference and issues a verdict. It takes the target values only from the released reference files and never from the submission, so a participant cannot influence the target. Where possible it also recalculates what is claimed. For the cantilever, for example, a participant submits only the distribution of material, and the scorer itself computes how well that design performs.

\item \emph{Scoring contract} (the marking scheme). The scoring contract is the complete set of rules that the scorer applies: which observables are compared, how differences are measured, and how large a difference is allowed. It has a version number, because a verdict can be interpreted only if one knows which rules produced it. All results in this paper use contract 1.0 unless an earlier development version is named.
\end{enumerate}

\subsection{From a computed result to a verdict}\label{sec:verdict}
The scorer evaluates every observable in two steps. First, the difference between the computed result and the reference is expressed as a single dimensionless number, the normalized discrepancy \(e\). Second, \(e\) is compared with a tolerance \(\varepsilon\), taking into account the uncertainty \(u\) of the reference, and a verdict is issued. A dimensionless measure is needed because the observables have different units and very different magnitudes: contact pressures in MPa, gaps in micrometres, temperatures in kelvin and forces in newtons. Normalization allows the same tolerance to be applied to all of them.

\emph{Step 1: the normalized discrepancy.} Let \(y\) be the submitted value of an observable and \(y_*\) its reference value. Each may be a single number or a list of values recorded during the loading history. The normalized discrepancy is
\begin{equation}
 e=\frac{\norm{y-y_*}_2}{s},
 \label{eq:rule}
\end{equation}
where \(\norm{\cdot}_2\) is the square root of the sum of squares and \(s>0\) is the \emph{scale}, a typical size of the observable. The scale gives the difference its meaning: a difference of 1 N is negligible in a force of 1000 N but serious in a force of 2 N. For a single number, \(s=|y_*|\) and \(e\) is the familiar relative error: a computed force of 100.5 N against a reference of 100 N gives \(e=0.005\), or 0.5\%. Where a reference value is zero, another scale is stated. For a history, \(s=\norm{y_*}_2\), so that \(e\) measures the discrepancy over all recorded steps relative to the overall size of the history. All recorded steps, which we call \emph{stations}, have equal weight.

The choice of scale can hide an error, and three precautions are taken.
\begin{itemize}
\item \emph{Temperatures} are measured as the rise above ambient temperature. An error of 10 K in a rise of 100 K is an error of 10\%, but it would appear as only 2.5\% if it were divided by the absolute temperature of 400 K.
\item \emph{The two reaction forces of the strip} are compared separately, so that a large axial force cannot hide an error in a smaller shear force.
\item \emph{The final reaction forces of the strip} are also compared on their own, because large forces earlier in the history can hide an error at its end (Sect.~\ref{sec:fstrip}).
\end{itemize}

\emph{Step 2: the verdict.} The largest acceptable discrepancy is the tolerance \(\varepsilon\). All verdicts in this paper use \(\varepsilon=0.01\), that is, 1\%. If every reference were perfect, it would be enough to check whether \(e\) is smaller than \(\varepsilon\). Since a reference may itself be slightly wrong, its normalized uncertainty \(u\), also called the \emph{allowance}, is taken into account. Four verdicts are possible:
\begin{enumerate}
\item \emph{Pass}, if \(e+u\leq\varepsilon\). The discrepancy is acceptable even if the reference is wrong by its full uncertainty in the unfavourable direction.
\item \emph{Fail}, if \(e-u>\varepsilon\). The discrepancy is too large even if the reference is wrong by its full uncertainty in the favourable direction.
\item \emph{Unresolved}, if neither condition holds. The discrepancy is so close to the tolerance that the uncertainty of the reference decides the outcome, and no conclusion can be drawn.
\item \emph{Withheld}, if \(u>\varepsilon/5\) or if no reference exists. The reference is not good enough to judge any result. The limit means that the uncertainty of the reference may use up at most one fifth of the tolerance. This rule is applied before the other three.
\end{enumerate}
As an illustration, suppose that \(\varepsilon=0.01\) and \(u=0.002\). A discrepancy of 0.005 passes, one of 0.020 fails and one of 0.009 is unresolved, because \(0.009+0.002\) exceeds the tolerance while \(0.009-0.002\) does not. If \(u\) were 0.003, the verdict would be withheld whatever the discrepancy.

A case passes only when every required observable passes and the additional checks described below are satisfied; if any one of them fails, the case fails. A submission that is incomplete or wrongly formatted, or that comes from a run that did not finish, is called \emph{invalid} and receives no verdict.

The value of \(u\) depends on where the reference comes from. For an exact solution it is zero. When the reference comes from two separately written programs, \(u\) is twice the normalized difference between them, and never less than \(10^{-10}\), so that chance agreement in the last digits is not mistaken for perfect knowledge. The estimates for the design and its gradient are described in Sect.~\ref{sec:design}. An uncertainty obtained from two programs has an important limitation: both may contain the same modelling assumption or the same discretization error, and their agreement would not reveal it. A pass against such a reference shows that the prescribed calculation has been reproduced. It does not show that the result is close to the exact solution of the governing equations.

Table~\ref{tab:tracks} collects these rules for each problem. Its last column lists the additional checks. Most of them need no reference, because they follow from mechanics alone: two contacting surfaces cannot overlap or pull on each other, for example, and a strip that has not yet been loaded must have zero reaction force.

\begin{table}[tb]
\caption{Scoring rules for each problem at \(\varepsilon=0.01\). The scale \(s\) enters Eq.~\eqref{eq:rule} and the allowance \(u\) the verdict rules of Sect.~\ref{sec:verdict}. ``Two-solver'' means \(u=\max(10^{-10},2\delta)\), with \(\delta\) the normalized difference between two implementations. An asterisk marks a reference value. Symbols are defined in the sections on the individual problems; Q1 denotes bilinear four-node elements.}\label{tab:tracks}
\footnotesize\begin{tabularx}{\linewidth}{@{}llYYY@{}}\toprule
Problem & Track & Scored observables & Scale and allowance & Additional checks\\\midrule
Annuli & continuum & \(p\), \(g\), \(u_r(c)\) histories & History norm; \(u=0\) & \(g\geq-10^{-10}\) mm, \(p\geq-10^{-8}\) MPa, \(\max|pg|/(g_0\max p_*)\leq10^{-8}\)\\
Strip & closed & \(F_x\), \(F_y\) (17 states), \(W_{\rm obs}\); end values of \(F_x\), \(F_y\) & Separate norms and \(|F_*(\text{end})|\); two-solver & \(F(0)=0\); \(W_{\rm obs}\) consistent with the submitted \(F\); no extra increments\\
Wall & thermal & Rises at \(P_1\), \(P_2\) (22 times) & Norm of the rise; two-solver & Tip displacement withheld\\
Design & closed & Reanalysed work \(J(x)\) of the submitted design \(x\), one-sided & \(|J_*|\) of best-known design; two tolerances & Bounds (slack \(10^{-10}\)) and mean raw volume (slack \(10^{-6}\))\\
Gradient & closed & \(g^\top d_i\), \(i=1,2,3\) & Finest centred difference of the work \(J\); ladder & Taylor slopes in \([1.8,2.2]\)\\
Elastic & closed & Nodal field & Field norm; two Q1 assemblies & \(\norm{b-Au}/\norm b\leq10^{-8}\); zero boundary values\\
Elastic & continuum & 49 probes (or the Q1 field) & Exact probe norm; \(u=0\) & --\\\bottomrule
\end{tabularx}\end{table}

The next five sections apply these rules to the five problems. Each section describes the problem, the origin of its reference and the results of the correct solvers; the deliberate mistakes follow in Sect.~\ref{sec:faults}. We begin with the annuli because they are the simplest case for the scoring rules. Their reference is exact at every load step, so \(u=0\) and only two verdicts, pass and fail, are possible. The strip, the wall and the cantilever then introduce references that are less certain: agreement between two programs, a reference for only some of the outputs, and a best-known design. The elastic square returns to an exact solution and serves as the control.

Each section also shows the finite-element mesh of its problem. The meshes are deliberately small and regular, so that every case can be repeated on a desktop computer and the mesh can be described completely by a few numbers in the case file. On the closed track the mesh is part of the problem statement, and a coarse mesh is no disadvantage there, because the question is whether two programs solve the same discrete problem. The effect of refining the meshes of the strip and the wall is examined in Appendix~\ref{secA1}.

\section{Thermally driven annuli: contact opening and closure with an exact reference}\label{sec:ring}
Many engineering assemblies consist of one cylindrical part fitted inside another with a small clearance or interference. Examples are bearings and gears shrink-fitted onto shafts, liners in engine cylinders, multi-layer pressure vessels, and nuclear fuel pellets inside their metal cladding. When the temperature changes, the two parts expand by different amounts, so the gap between them can close, contact pressure can build up, and the parts can separate again. The annuli reduce this situation to its simplest form: two concentric elastic rings, each at its own uniform temperature.

The annuli supply an exact test of a changing contact state. We assume small strains, plane stress and frictionless contact, with no load on the bore of the inner ring or on the exterior of the outer ring, which we call the sleeve. The loading consists of two prescribed temperature rises, \(\Delta T_i\) in the inner ring and \(\Delta T_o\) in the sleeve. Both are measured from the ambient temperature, at which the rings are free of stress and separated by the initial clearance. Nominal radii are \(a=1,\ b=2,\ c=3\) mm. A radial clearance \(g_0=0.004\) mm enters the linearized gap at the nominal common radius \(b\), which removes any ambiguity about which physical radius enters the compliances. The inner and outer moduli are 70 and 150 GPa, the Poisson ratios 0.30 and 0.28, and the expansion coefficients \(12\times10^{-6}\) and \(8\times10^{-6}\ \mathrm{K}^{-1}\).

\begin{figure}[tb]\centering\includegraphics[width=\linewidth]{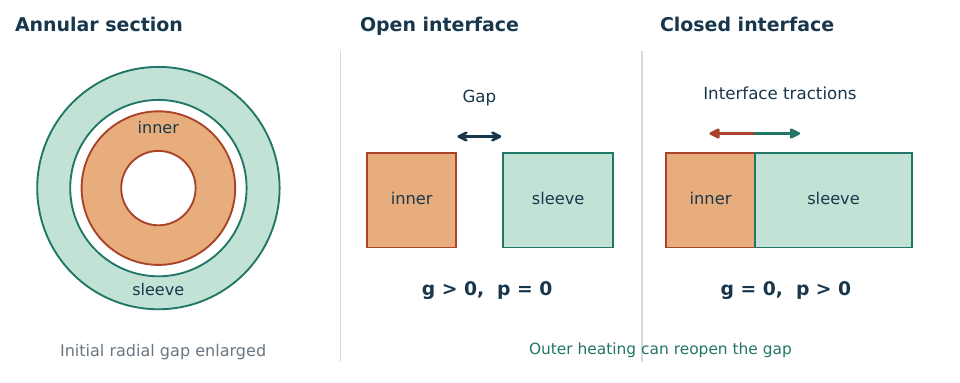}
\caption{Thermally driven annuli and local views of the frictionless interface. The white band in the section enlarges the initial clearance. The arrows at a loaded interface show the opposing tractions on the two bodies. At the transition itself, both gap and pressure vanish.}\label{fig:ringschem}\end{figure}

Analytical solutions for heated layered cylinders in generalized plane strain \cite{Vedeld2014} and for press-fitted orthotropic cylinders \cite{Croccolo2013} show why the annular geometry is attractive: radial symmetry makes the interface response tractable. Here the initial clearance and the independently heated sleeve let one specimen visit both branches in Fig.~\ref{fig:ringschem}. The gap is informative while the rings are apart, the pressure while they touch, and at first contact both vanish. Checking both throughout the path tests the normal complementarity condition shared by general contact algorithms, including primal--dual active-set methods \cite{Hueeber2008}. For discretized interfaces El-Abbasi and Bathe distinguish patch-test performance, governed by the accuracy of the contact integrals, from stability, governed by the assumed contact pressure distribution \cite{ElAbbasiBathe2001}. The radial annuli exercise neither property, because their interface is a single point, but the same principle, that different contact properties need different checks, motivates scoring the pressure history, the gap history and the sign and complementarity conditions separately.
\begin{figure}[tb]\centering\includegraphics[width=\linewidth]{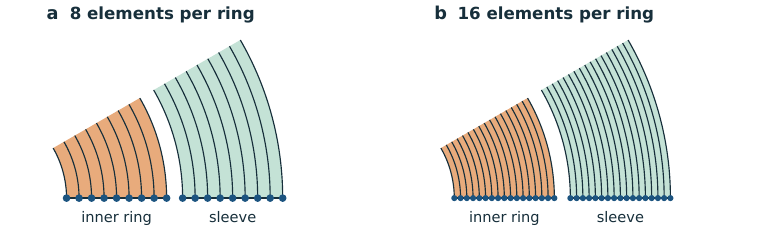}
\caption{Finite-element meshes of the annuli with (a)~eight and (b)~sixteen elements per ring; meshes with 4 and 32 elements are also used. A sector is drawn for clarity. The dots are the nodes along the radius, and the gap between the rings is enlarged.}\label{fig:meshring}\end{figure}

For positive compressive pressure \(p\), define the positive interface compliances \(C_i,C_o\). The Lam\'e radial displacement field gives
\begin{align}
 C_i &= \frac{b[(1-\nu_i)b^2+(1+\nu_i)a^2]}{E_i(b^2-a^2)},&
 C_o &= \frac{b[(1-\nu_o)b^2+(1+\nu_o)c^2]}{E_o(c^2-b^2)}, \label{eq:lame}\\
 g_f &= g_0+b(\alpha_o\Delta T_o-\alpha_i\Delta T_i), \nonumber\\
 p &= \max\{0,-g_f/(C_i+C_o)\},& g &= \max\{0,g_f\}. \label{eq:gap}
\end{align}
Here \(g_f\) is the gap that would exist if the rings could pass through each other freely; a negative value means that they would overlap and must therefore be in contact. \(C_ip\) is the inward motion of the outer surface of the inner ring and \(C_op\) the outward motion of the sleeve bore; together they cancel the free penetration when contact is active. The exterior displacement is
\begin{equation}
 u_r(c)=c\,\alpha_o\,\Delta T_o+\frac{2cb^2p}{E_o(c^2-b^2)} .
\end{equation}
With the sleeve at ambient temperature, contact closes when the rise of the inner ring reaches 166.67 K. Two loading histories are used, called inner heating and sleeve heating. Their successive temperature rises, in kelvin, are
\[
\begin{aligned}
 \text{Inner heating:}\quad \Delta T_i&=0,\,140,\,165,\,170,\,260,\,310,\,178,\,164,\,65,\,230,\,0,\\
 \Delta T_o&=0\ \text{throughout};\\[4pt]
 \text{Sleeve heating:}\quad \Delta T_i&=0,\,160,\,220,\,280,\,280,\,280,\,280,\,280,\,140,\,0,\\
 \Delta T_o&=0,\,0,\,0,\,0,\,100,\,180,\,70,\,0,\,0,\,0.
\end{aligned}
\]
These values are temperature differences, not absolute temperatures. A value of zero means that the ring is at ambient temperature; if ambient were \(20\,^{\circ}\)C, a rise of 280~K would correspond to \(300\,^{\circ}\)C. The ambient temperature itself need not be specified, because the material constants are taken as independent of temperature and only the rises enter the equations. Each path crosses the contact boundary four times and ends at ambient temperature with the interface open, where the exact exterior displacement is zero. A code that identifies the final contact state correctly returns this value whatever it did earlier; one that carries a wrong state into the last station does not (Sect.~\ref{sec:fannuli}). The response at a given temperature pair is reversible, so this example checks branch selection without material memory.

\begin{figure}[tb]\centering\includegraphics[width=\linewidth]{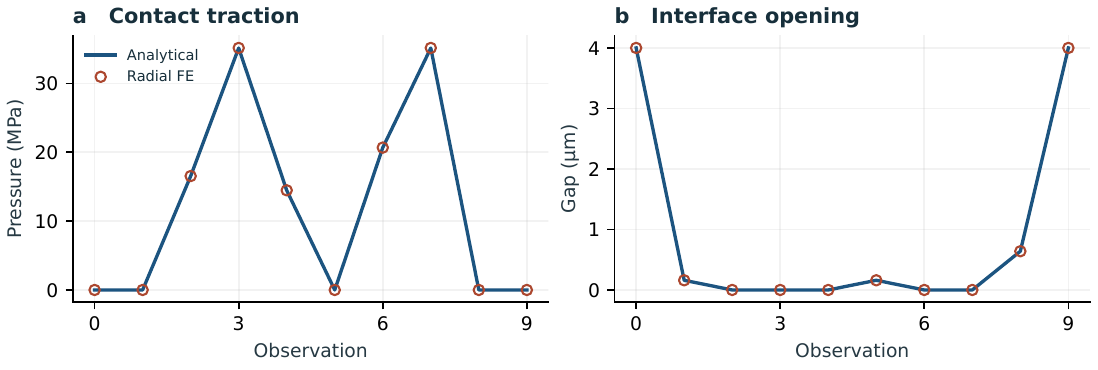}
\caption{Contact pressure and gap in the sleeve-heating experiment. The analytical curve and the eight-element-per-annulus calculation are sampled at the same ten pairs of temperature rises, numbered from 0. The opening at station 5 is caused by raising the sleeve 180 K above ambient while the inner ring is held at 280 K above ambient.}\label{fig:ring}\end{figure}

The numerical entrant uses two independently meshed radial bars in the axisymmetric weak form with strains \((u_r',u_r/r)\), linear elements and four-point Gauss integration of the plane-stress stiffness. Because the problem is axisymmetric, only the radius is divided into elements, and each element represents a complete thin ring (Fig.~\ref{fig:meshring}). An active-set solve applies zero pressure in the open state and introduces an interface pressure multiplier in contact. The continuum check requires nonnegative gap and pressure within the thresholds of Table~\ref{tab:tracks} and a negligible product \(pg\), in addition to agreement on all three histories. Figure~\ref{fig:ring} compares the finite-element and analytical predictions on the sleeve-heating path. The largest normalized history discrepancy over the three observables decreased from \(2.47\times10^{-3}\) with four elements per annulus to \(3.94\times10^{-5}\) with 32, on both paths, a ratio of 62.6 over three element doublings.

\section{Two-scale elastoplastic strip: two paths to one displacement}\label{sec:strip}
Many structural materials combine a ductile metal with a stiffer and stronger second phase. Metal-matrix composites, such as aluminium or titanium reinforced with ceramic fibres or particles, are used where low weight must be combined with stiffness, wear resistance or strength at high temperature, for example in brake discs, engine pistons and aerospace components. Their behaviour is decided at the scale of the reinforcement, which is far too small to be meshed in a model of the whole component. A two-scale analysis, often called FE\(^2\), overcomes this by attaching a small finite-element model of the microstructure to every integration point of the structural model. The small model takes the place of a material law: it receives the local strain and returns the average stress.

\begin{figure}[tb]\centering\includegraphics[width=\linewidth]{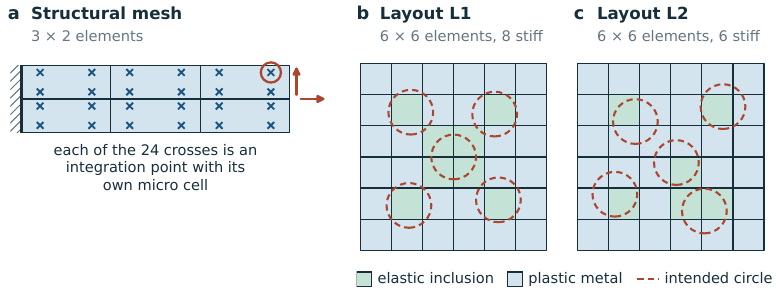}
\caption{Finite-element meshes of the strip. (a)~Structural mesh, clamped on the left and moved on the right (arrows). Each cross is an integration point with its own micro cell. (b,\,c)~The two micro cells, called layout L1 and layout L2. They differ only in the positions of the five circles. An element is stiff (elastic inclusion) if its centre lies inside a circle, which gives eight stiff elements in L1 and six in L2. In one calculation every integration point, for example the circled one, uses the same layout.}\label{fig:meshstrip}\end{figure}

The strip is a small example of such an analysis under combined stretching and shearing. It tests whether a nested two-scale calculation keeps track of material memory: every macroscopic integration point carries its own microstructural cell, whose plastic state must be stored, updated and recalled correctly at each increment. A plane-strain strip occupies \(4\times1\) mm with unit out-of-plane thickness. The left edge is clamped, every node of the right edge follows the same two prescribed displacement components, and the long faces are traction-free. Each of the four quadrature points of a macro element carries a square representative cell with five elastic inclusions in a plastic matrix and affine boundary displacement, \(u_\mu= \bar{\bm\varepsilon} x_\mu\). Full Gauss integration is used on \(3\times2\) bilinear macro elements and \(6\times6\) bilinear cell elements. A cell element belongs to an inclusion when its centroid lies strictly inside one of the five frozen circles of radius 0.12 in unit-cell coordinates; at this resolution each inclusion occupies one to four cell elements. Two arrangements of the inclusions are studied. They are called \emph{layout L1} and \emph{layout L2} and are shown side by side in Fig.~\ref{fig:meshstrip}. Both contain five circles of the same size and use the same two materials; only the positions of the circles differ. On this coarse mesh the difference in position also changes the number of stiff elements, which is eight in L1 and six in L2, so the two layouts should be regarded as two different microstructures. Using two of them shows whether an observation depends on one particular arrangement. Layout L2 was also kept out of the fault study, so that it could serve as a fresh test case (Sect.~\ref{sec:fstrip}). The microstructure is deliberately coarse: the problem tests the bookkeeping of a nested history-dependent solve, not homogenized properties. Appendix~\ref{secA1} shows how far the frozen discretization is from its continuum limit: refining the cell changes the peak reaction by up to 23\% and one end reaction by more than its own magnitude.

The inclusions are elastic and the matrix is elastoplastic for two reasons. The first is physical. The cell represents a metal reinforced by ceramic fibres that run perpendicular to the plane. Ceramics are several times stiffer than the metal and do not yield at the stresses at which the metal flows, so it is reasonable to let only the matrix deform plastically. Fracture of the fibres and separation from the matrix are not modelled. The second reason concerns the test itself. If the cell were made of one uniform material, the prescribed boundary displacement would produce the same strain everywhere, and the whole cell would behave as a single material point. The stiff inclusions prevent this. They force the surrounding metal to deform unevenly, so that every integration point of the metal acquires its own plastic history, which the program must store and update correctly.

\begin{figure}[tb]\centering\includegraphics[width=\linewidth]{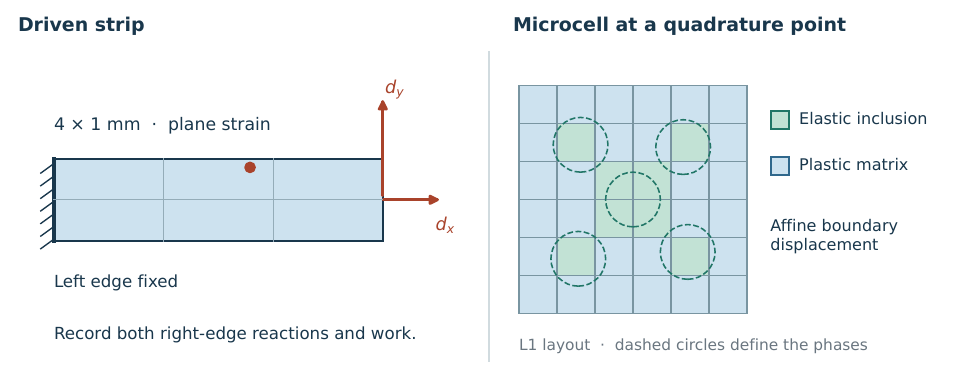}
\caption{A prescribed right-edge motion drives the strip. Each macroscopic quadrature point, such as the marked point, has its own microcell state. In layout L1 the dashed circles locate the five inclusions; the shaded cell elements show the actual phase assignment by centroid.}\label{fig:stripschem}\end{figure}

The two-scale construction in Fig.~\ref{fig:stripschem} follows the idea of obtaining the macroscopic response from local finite-element problems, as in the fibre composite of Feyel and Chaboche \cite{Feyel2000}. Kouznetsova et al.\ varied the spatial arrangement of heterogeneities to study its effect on the macroscopic response \cite{Kouznetsova2001}. We vary the inclusion layout and the loading order separately by running both paths on both layouts. Within one layout the shared displacement endpoint removes geometry and final kinematics as explanations for different end reactions. Figure~\ref{fig:meshstrip} shows the meshes at both scales. A complete calculation therefore solves 24 micro cells of 36 elements each at every iteration of the structural model.

The matrix has \(E=70\) GPa, \(\nu=0.30\), initial yield strength \(\sigma_{y0}=200\) MPa and linear isotropic and Prager moduli \(H_i=1\) and \(H_k=2\) GPa. The elastic inclusions have \(E=400\) GPa and \(\nu=0.20\). With backstress \(\bm\beta\), accumulated equivalent plastic strain \(\kappa\) and deviatoric stress \(\bm s\),
\begin{equation}
 \phi=\sqrt{3/2}\,\norm{\bm s-\bm\beta}-(\sigma_{y0}+H_i\kappa),
 \qquad \dd\kappa=\sqrt{2/3}\,\norm{\dd\bm\varepsilon^p},
 \qquad \dd\bm\beta=\tfrac23 H_k\,\dd\bm\varepsilon^p .
 \label{eq:j2}
\end{equation}
Associative flow and a backward-Euler radial return advance a stress-free virgin state, and the accepted internal state at the preceding increment supplies every trial within a Newton iteration. Accuracy of the integrated constitutive history depends on the update scheme and its increments \cite{Ortiz1985}, and nonproportional cyclic loading has been treated as a separate case for the numerical integration of elastoplastic models \cite{Sotolongo1986}, while consistency between the tangent and the update governs Newton convergence \cite{Simo1985}. Freezing the increments therefore makes the converged history independent of the tangent, which the fault study confirms (variant S4 in Sect.~\ref{sec:fstrip}).

\begin{figure}[tb]\centering\includegraphics[width=\linewidth]{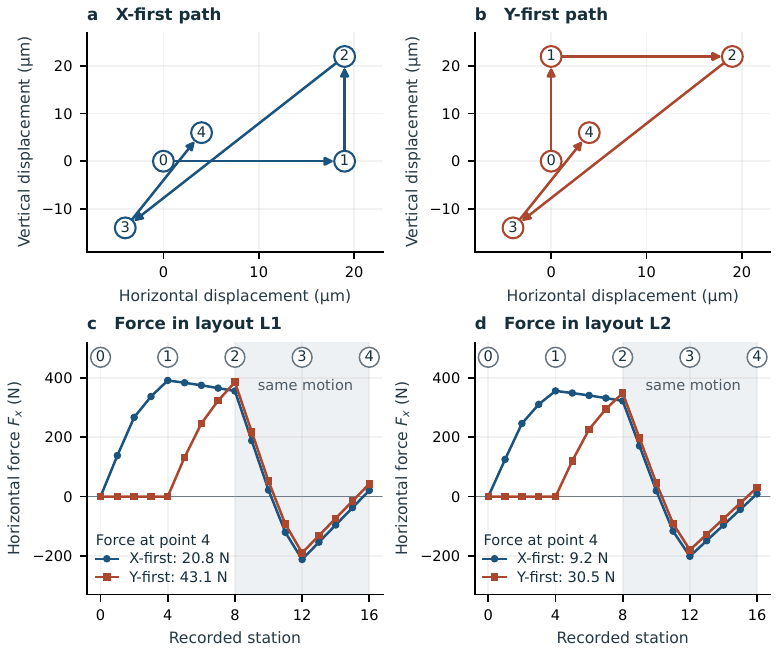}
\caption{Loading and response of the strip. (a,\,b)~Imposed displacement of the right edge on the X-first and Y-first paths. The numbers mark the corner points in the order in which they are visited. The paths differ only between points 0 and 2. (c,\,d)~Horizontal force on the right edge at the 17 recorded stations, for micro cells with layout L1 and layout L2. The circled numbers are the points of (a) and (b). In the shaded part the edge moves identically on both paths, but the forces remain different because the metal has a different plastic history. The legend gives the force at the end of the path.}\label{fig:strip}\end{figure}
The right edge is moved along one of two paths, shown in Fig.~\ref{fig:strip}a,b. Both start at point~0, the undeformed state. On the \emph{X-first} path the edge is first pulled horizontally to \((0.019,0)\) mm and then moved vertically. On the \emph{Y-first} path it is first moved vertically to \((0,0.022)\) mm and then pulled horizontally. The two paths meet at point~2, \((0.019,0.022)\) mm. From there they are identical: the motion reverses to point~3, \((-0.004,-0.014)\) mm, and ends at point~4, \((0.004,0.006)\) mm. Each of the four straight segments is divided into four equal intervals, and the forces are recorded at the end of each interval. Together with the starting state this gives 17 recorded states, or stations, numbered 0 to 16; points 0 to 4 are stations 0, 4, 8, 12 and 16. Each interval is computed in four equal increments, so a complete path requires 64 updates of the plastic state. From the recorded forces we also compute the signed work done on the strip,
\begin{equation}
 W_{\rm obs}=\sum_{j=1}^{16}\tfrac12(\bm F_j+\bm F_{j-1})
                     \mathbin{\cdot}(\bm d_j-\bm d_{j-1})
 \label{eq:work}
\end{equation}
where \(\bm d_j\) is the displacement of the right edge at station \(j\) and \(\bm F_j=(F_x,F_y)\) is the force needed to hold it there. The trapezoidal rule is part of the definition, so that every program computes the same quantity. The work includes elastic energy that could be recovered on unloading and is therefore not the same as the energy dissipated by plastic flow.

\begin{table}[tb]\caption{Results for the strip at the end of the path (point 4 in Fig.~\ref{fig:strip}). \(F_x\), \(F_y\): horizontal and vertical force on the right edge. \(W_{\rm obs}\): total work done on the strip, Eq.~\eqref{eq:work}. Difference: largest normalized difference between the two independent programs. The final displacement is the same in all four rows.}\label{tab:strip}\centering\small
\begin{tabular}{@{}llrrrr@{}}\toprule Layout & Path & \(F_x\) (N) & \(F_y\) (N) & \(W_{\rm obs}\) (N mm) & Difference\\\midrule
\striprows\bottomrule\end{tabular}\end{table}
Figure~\ref{fig:strip}c,d shows the horizontal force along both paths. Up to point~2 the curves are very different, as expected, because the edge moves differently. After point~2 the edge moves in exactly the same way on both paths, yet the forces do not become equal. The metal has yielded in a different order and retains different plastic strains, and this difference survives the reversal of the load. At point~4 the strip has the same final displacement on both paths, but in layout L1 the horizontal force is 20.8~N on the X-first path and 43.1~N on the Y-first path, more than twice as large. Layout L2 shows the same behaviour with 9.2 and 30.5~N. A code that loses or corrupts the stored plastic state would not reproduce this difference, which is why the strip is a useful test.

Table~\ref{tab:strip} lists the values at the end of the path. Its columns have the following meaning.
\begin{itemize}
\item \emph{Layout} is the arrangement of inclusions in the micro cell, L1 or L2 (Fig.~\ref{fig:meshstrip}b,c).
\item \emph{Path} is the order in which the edge is first moved, X-first or Y-first (Fig.~\ref{fig:strip}a,b).
\item \(F_x\) and \(F_y\) are the horizontal and vertical forces, in newtons, that must act on the right edge to hold it at point~4. A positive value acts to the right or upward.
\item \(W_{\rm obs}\) is the total work done on the strip along the whole path, from Eq.~\eqref{eq:work}.
\item \emph{Difference} compares our two independent programs. It is the normalized discrepancy of Eq.~\eqref{eq:rule} between them, computed for the complete histories of \(F_x\) and \(F_y\), for their final values and for the work; the largest of these is listed. Values of the order of \(10^{-11}\) or smaller mean that the two programs agree almost to rounding error.
\end{itemize}

The two programs were written differently on purpose. One solver uses PyTorch kernels, engineering shear, an explicit backstress and boundary-force condensation. The other uses only NumPy and SciPy, integrates the material in a six-component orthonormal Mandel basis, recovers the Prager backstress from plastic strain and forms the homogenized tangent by eliminating interior corrections. The two programs share no solver module: each reads the fixture, builds both meshes and the phase assignment, assembles equilibrium and iterates the nonlinear state on its own. Both were developed for this study from the same specification, so their agreement cannot exclude a shared misreading of that specification. Both ran all four frozen paths without an additional cutback, which matters because a new constitutive increment changes the plastic state even when a code recovers the same imposed displacement at an observation.

\section{Deposited wall: material activation and fixture release}\label{sec:wall}
Metal additive manufacturing produces a component by the successive deposition of layers with a laser, an electron beam or an electric arc as the heat source. Each deposited layer cools and contracts while it is bonded to material that is already colder, and this constraint generates residual stresses that persist after the component has reached ambient temperature. While the component remains attached to a rigid base plate, these stresses produce little visible deformation. Once it is separated from the plate or released from its fixture, the stresses are partly relieved and the component distorts. Residual stress and distortion are among the principal limitations of these processes \cite{Denlinger2015,Phan2019}, since they may cause cracking during fabrication or deviations from the specified geometry.

Because experimental trials are slow and costly, thermomechanical finite-element analysis is widely used to predict distortion and to select the deposition sequence, the dwell time between layers or a compensated initial geometry. Such an analysis places three demands on an implementation that do not arise in conventional structural analysis. First, the computational domain grows with time, so that elements must be activated at the correct instant, at the correct temperature and free of spurious stress. Second, the yield strength depends on temperature, and at sufficiently high temperature the accumulated plastic strain is erased by annealing. Third, part of the mechanical support is removed at the end of the process, and the resulting deflection depends on the entire preceding thermal and mechanical history. An error in any of these operations may remain undetected, because the computed temperature field and deformed shape can still appear plausible.

The wall considered here combines these three features in a problem small enough to be solved repeatedly. It is a simplified model intended for the verification of computer programs rather than the prediction of a particular build. Two layers are deposited on a rectangular substrate, one after the other, by a heat source that travels along the centreline of the wall. Each pass is followed by a pause, the dwell. The whole bottom face of the substrate is held fixed during deposition and during the final cooling. It is then released everywhere except near one end, and equilibrium is computed once more, so that the free part can bend. Temperatures are recorded at two points, called probes: \(P_1\) at the interface between wall and substrate, and \(P_2\) inside the substrate, where heat arrives by conduction. The main mechanical result is the vertical displacement of the free end after release, positive upward, which we call the tip displacement.

\begin{figure}[tb]\centering\includegraphics[width=\linewidth]{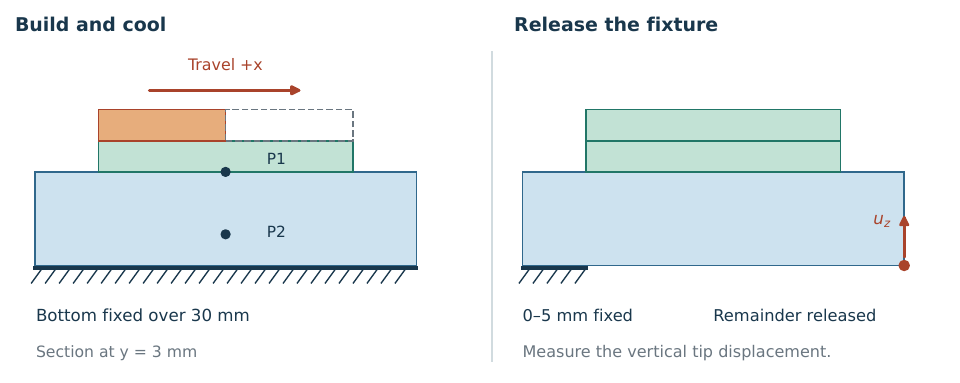}
\caption{Longitudinal section through the two probes. A moving source deposits the second layer over the first; the dashed outline shows material still to be added. After cooling only the first 5 mm of the substrate bottom remain restrained. The arrow at the free end defines positive vertical displacement. The vertical dimension is enlarged.}\label{fig:wallschem}\end{figure}

Figure~\ref{fig:wallschem} locates these observations. Thermal deposition models must specify how newly added material enters the heat balance \cite{Michaleris2014}. Denlinger et al.\ studied how the physical dwell between layers affects residual stress and distortion \cite{Denlinger2015}; we hold that dwell fixed when varying how often the mechanical equations are advanced. Work on sequential heating approximations likewise motivates tracking distortion as well as the thermal history \cite{Bayat2020}. In the AM-Bench experiments, Phan et al.\ measured residual strains and part deflections after partial separation from the build plate \cite{Phan2019}. Our partial release gives a corresponding mechanical observable in a synthetic geometry. Its value must be verified for the specified wall before it can serve as a target.

Tables~\ref{tab:wallpar} and \ref{tab:wallmech} list all constants of the problem with their source or the reason for their choice. The metal is Ti--6Al--4V, a titanium alloy that is widely used in additive manufacturing. Its properties are those tabulated by Lu et al.\ for the simulation of directed energy deposition \cite{Lu2019}, who take them from Parry et al.\ \cite{Parry2016}. The elastic modulus and the yield strength vary with temperature as tabulated. The heat capacity, the conductivity, Poisson's ratio and the expansion coefficient are held constant at their tabulated values for 500\,\(^\circ\)C. Constant thermal properties keep the heat equation linear, so that two programs can be compared almost to rounding error. The absorbed power, the scan speed and the annealing temperature also follow Lu et al. The geometry, the dwell, the surface exchange coefficients, the dimensions of the heat source and the hardening modulus are our own choices.

A realistic alloy does not make the problem a prediction of a real build. Latent heat, melt flow and the variation of the thermal properties are omitted, and directly under the source the computed temperature reaches about 3770~K in the base case, where the alloy would be molten. These simplifications do not affect the purpose of the problem, because every program solves the same stated equations with the same constants.

\begin{figure}[tb]\centering\includegraphics[width=\linewidth]{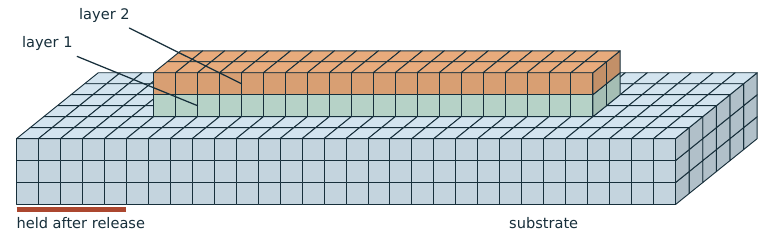}
\caption{Base mesh of the wall after both layers have been deposited: 540 elements in the substrate and 40 in each layer. The bar marks the part of the bottom face that remains fixed after release.}\label{fig:meshwall}\end{figure}

Figure~\ref{fig:meshwall} shows the base mesh. The substrate and the layers are divided into eight-node cubes with an edge of 1 mm, so that there are three elements through the thickness of the substrate and one through each layer. Temperature and displacement are computed on the same mesh.

\begin{table}[tbp]\caption{Wall problem: geometry, process and heat transfer. Coordinates in mm: \(x\) along the scan, \(y\) across the wall, \(z\) upward from the bottom of the substrate. Entries marked \cite{Lu2019} are taken from that work; all others are choices made for this problem. Temperatures quoted in the last column were computed for the base case.}\label{tab:wallpar}\centering\footnotesize\renewcommand{\arraystretch}{1.15}
\begin{tabular}{@{}>{\raggedright\arraybackslash}p{.19\linewidth}>{\raggedright\arraybackslash}p{.31\linewidth}>{\raggedright\arraybackslash}p{.43\linewidth}@{}}\toprule
Quantity & Value & Source or reason\\\midrule
Substrate & \(30\times6\times3\) mm & Whole millimetres, so that cubes represent the geometry exactly at every refinement level\\
Layers & Two, each \(20\times2\times1\) mm, at \(5\leq x\leq25\), \(2\leq y\leq4\) & Two is the smallest number for which a layer is added to deposited material\\
Scan speed \(v\) & 10 mm/s in \(+x\), along \(y=3\) & As in \cite{Lu2019}; the source advances 1 mm, one activation strip, in each base time step of 0.1 s\\
Dwell & 2 s after each pass & \(P_1\) cools to 669 K, so the second layer meets material that is still warm\\
Final cooling & 100 s, in 12 steps that end at \(100\,(j/12)^3\) s & All temperatures return to within 1 K of ambient, so the released deflection is not a transient thermal effect\\
Part kept fixed & \(x\leq5\) mm of the bottom face & Leaves a free length of 25 mm that can bend\\
Observations & \(P_1=(15,3,3)\), \(P_2=(15,3,1)\), tip at \((30,3,0)\) & Mid-length of the wall; free end\\[3pt]
Ambient \(T_0\) & 300 K & Initial temperature and temperature of new material\\
Heat capacity \(\rho c\) & 2.83185 mJ/(mm\(^3\) K) & \(\rho=4350\) kg/m\(^3\) and \(c=651\) J/(kg K) at 500\,\(^\circ\)C \cite{Lu2019}\\
Conductivity \(k\) & 12.6 mJ/(s mm K) & 12.6 W/(m K) at 500\,\(^\circ\)C \cite{Lu2019}\\
Surface exchange \(h\) & 0.02 mJ/(s mm\(^2\) K); 1 at the substrate bottom & Weak loss to the air; the larger value represents contact with the fixture, the main path for heat loss\\[3pt]
Source power \(Q\) & \(3\times10^5\) mJ/s (300 W) & Laser power of 1000 W with an absorbed fraction of 0.3 \cite{Lu2019}\\
Half-width \(a\), depth \(b\) & 1.5 mm, 1.5 mm & Source covers the 2 mm wide wall and reaches below the 1 mm layer\\
Length \(c_s\) & 1.5 mm in front, 3 mm behind & Ratio as in the weld example of Goldak et al.~\cite{Goldak1984}\\
Fraction \(f\) & 0.6 in front, 1.4 behind & As in the same example; the two must add to 2\\\bottomrule
\end{tabular}\end{table}
\paragraph{Activation.} Each layer is partitioned along the scan into twenty 1 mm strips with fixed centroids \(x_j=4.5+j\) mm. With the source centre at \(x_s(n)=5+nv\Delta t\) at pass step \(n\), strip \(j\) of the layer being built is active from the first step at which
\begin{equation}
 x_j\leq x_s(n)+c_f,\qquad c_f=1.5\ \mathrm{mm},
 \label{eq:activation}
\end{equation}
and remains active thereafter; the substrate and all earlier layers are active. Spatial refinement therefore subdivides an existing birth region instead of moving it.

\paragraph{Heat.} The temperature follows from an energy balance. In every small volume of the active solid, the heat that is stored equals the heat that flows in by conduction plus the heat supplied by the source; at every exposed face, heat is lost to the surroundings in proportion to the temperature difference:
\begin{equation}
 \rho c\,\dot T-\nabla\mathbin{\cdot}(k\nabla T)=q,
 \qquad -k\nabla T\mathbin{\cdot}\bm n=h(T-T_0).
 \label{eq:heat}
\end{equation}
Here \(T(\bm x,t)\) is the temperature at position \(\bm x\) and time \(t\), and \(\dot T\) its rate of change; \(\rho\) is the mass density, \(c\) the specific heat capacity and \(k\) the thermal conductivity; \(q\) is the heat supplied per unit volume and time; \(\bm n\) is the unit normal that points out of the solid; \(h\) is the surface exchange coefficient; and \(T_0\) is the ambient temperature. The first equation holds in the active solid and the second on its exposed faces, including the bottom of the substrate. All values are listed in Table~\ref{tab:wallpar}. The thermal properties are constant and latent heat is omitted.

The moving source follows Goldak's double ellipsoid \cite{Goldak1984}, a standard model of the heat that a weld pool delivers to the metal. The supplied heat decays in all directions from the source centre, faster ahead of the source than behind it:
\begin{equation}
 q=\frac{6\sqrt{3}\, f Q}{\pi^{3/2}a b c_s}
 \exp[-3(\xi^2/c_s^2+\eta^2/a^2+\zeta^2/b^2)].
 \label{eq:source}
\end{equation}
The position relative to the source centre is given by \(\xi=x-x_s\) along the scan, \(\eta=y-3\) across the wall and \(\zeta=z_{\rm top}-z\) below the top surface, where \(x_s\) is the current position of the source and \(z_{\rm top}\) the height of the top of the layer being built, in mm. \(Q\) is the absorbed power. The lengths \(a\), \(b\) and \(c_s\) set the half-width, the depth and the length of the heated region: at a distance of one such length from the centre, \(q\) has fallen to \(e^{-3}\), about 5\% of its value at the centre. The length \(c_s\) and the dimensionless fraction \(f\) take one value in front of the source centre (\(\xi\geq0\)) and another behind it. With the values of Table~\ref{tab:wallpar}, the ratio \(f/c_s\) is 0.400 mm\(^{-1}\) in front and 0.467 mm\(^{-1}\) behind, so that \(q\) is discontinuous at \(\xi=0\) by a factor of 7/6. Because the two fractions add to 2, \(q\) integrates to \(Q\) over the half-space \(\zeta\geq0\). The heat actually delivered is the integral over the active solid, which truncates the source. The source is off during dwell and cooling.

Equation~\eqref{eq:birth} below is the discrete form of Eq.~\eqref{eq:heat}. It is obtained in two standard steps. First, Eq.~\eqref{eq:heat} is multiplied by a finite-element shape function \(N_i\) and integrated over the active solid \(\Omega\). Integration by parts brings in the surface condition, and the temperature rise above ambient is interpolated from its nodal values, \(T-T_0=\sum_jN_j\theta_j\). This gives one equation per node, \(M\dot\theta+(K+H)\theta=p\), with
\[
\begin{aligned}
 M_{ij}&=\int_{\Omega}\rho c\,N_iN_j\,\dd V, &\qquad
 K_{ij}&=\int_{\Omega}k\,\nabla N_i\mathbin{\cdot}\nabla N_j\,\dd V,\\
 H_{ij}&=\int_{\Gamma}h\,N_iN_j\,\dd A, &\qquad
 p_i&=\int_{\Omega}q\,N_i\,\dd V ,
\end{aligned}
\]
where \(\Gamma\) is the exposed surface. \(M\) is the capacity matrix, \(K\) the conduction matrix, \(H\) the surface-exchange matrix (not to be confused with the hardening modulus \(H(T)\) below) and \(p\) the vector of nodal heat supply. Second, the rate is replaced by the backward difference \(\dot\theta\approx(\theta_{n+1}-\theta_n)/\Delta t\) between time steps \(n\) and \(n+1\), and all other terms are evaluated at the new time. Multiplying by \(\Delta t\) gives
\begin{equation}
 [M_{n+1}+\Delta t(K_{n+1}+H_{n+1})]\theta_{n+1}
 =M_n\theta_n+\Delta t\, p_{n+1}. \label{eq:birth}
\end{equation}

The matrices carry a step index because the solid grows: \(M_{n+1}\) is integrated over the solid after activation and \(M_n\) over the solid before it. The product \(M_n\theta_n\) is therefore the heat, measured from ambient, that was stored in the material present at the end of the previous step. Newly deposited material adds nothing to it, because it enters at ambient temperature. Replacing \(M_n\theta_n\) by \(M_{n+1}\theta_n\) may appear equivalent but is incorrect: a new element shares nodes with the warm material below it, and the substitution would assign to it heat that was never supplied. Sect.~\ref{sec:faults} shows that this substitution is detected.

Two programs solve Eq.~\eqref{eq:birth} independently. Both integrate \(M\) consistently, as written above, and lump \(H\), which means that the exchange of each face is divided equally among its four nodes. One program advances the full tensor-product grid with a linear solve restricted to active nodes; the other rebuilds a restricted scikit-fem mesh at each birth event and transfers the previous nodal heat content \(M_n\theta_n\) to it \cite{ScikitFem}.

\begin{table}[tb]\caption{Wall problem: mechanical properties of Ti--6Al--4V. The lower part gives the tabulated temperature dependence of the elastic modulus and the yield strength (called elastic limit in \cite{Lu2019}); values between the listed temperatures are interpolated linearly, and the end values apply outside the range.}\label{tab:wallmech}\centering\footnotesize\renewcommand{\arraystretch}{1.15}
\begin{tabular}{@{}>{\raggedright\arraybackslash}p{.19\linewidth}>{\raggedright\arraybackslash}p{.31\linewidth}>{\raggedright\arraybackslash}p{.43\linewidth}@{}}\toprule
Quantity & Value & Source or reason\\\midrule
Expansion \(\alpha\) & \(1.12\times10^{-5}\) K\(^{-1}\) & Value at 500\,\(^\circ\)C \cite{Lu2019}\\
Poisson ratio \(\nu\) & 0.37 & Value at 500\,\(^\circ\)C \cite{Lu2019}\\
Hardening \(H\) & \(0.02\,E(T)\), 2.2 GPa at 20\,\(^\circ\)C & Our choice of mild hardening; no value is given in \cite{Lu2019}\\
Annealing \(T_a\) & 1123.15 K (850\,\(^\circ\)C) & As in \cite{Lu2019}\\\bottomrule
\end{tabular}

\vspace{6pt}
\setlength{\tabcolsep}{4.5pt}\begin{tabular}{@{}lrrrrrrrrr@{}}\toprule
\(T\) (\(^\circ\)C) & 20 & 205 & 500 & 995 & 1100 & 1200 & 1600 & 1650 & 2000\\\midrule
\(E\) (GPa) & 110 & 100 & 76 & 15 & 5 & 4 & 1 & 0.1 & 0.01\\
\(\sigma_y\) (MPa) & 850 & 630 & 470 & 13 & 5 & 1 & 0.5 & 0.1 & 0.01\\\bottomrule
\end{tabular}\end{table}
\paragraph{Mechanics.} The mechanical calculation determines how the solid deforms and which stresses develop as it heats and cools. The coupling is one-way: the temperature drives the deformation, but the deformation does not change the temperature, because the heat generated by plastic work is negligible beside that of the source. The displacements are small compared with the dimensions of the wall, and inertia and gravity are neglected. At every instant the stress \(\bm\sigma\) must therefore satisfy equilibrium without body forces, and the strain \(\bm\varepsilon\) follows from the displacement \(\bm u\):
\[
 \nabla\mathbin{\cdot}\bm\sigma=\bm 0,\qquad
 \bm\varepsilon(\bm u)=\tfrac12\bigl(\nabla\bm u+\nabla\bm u^{\top}\bigr).
\]

The constitutive law relates the two. The total strain has three parts,
\[
 \bm\varepsilon=\bm\varepsilon^e+\alpha(T-T_0)\bm I+\bm\varepsilon^p .
\]
The thermal strain \(\alpha(T-T_0)\bm I\), where \(\alpha\) is the expansion coefficient and \(\bm I\) the identity tensor, is the equal expansion in all directions that a free piece of metal would undergo on heating. The plastic strain \(\bm\varepsilon^p\) is the permanent deformation that remains after unloading. Only the remaining elastic part \(\bm\varepsilon^e\) produces stress, through Hooke's law. Uniform heating of an unrestrained solid therefore causes no stress. Stress arises because hot metal is prevented from expanding, and later from contracting, by the colder metal around it.

The stress is limited by plastic yielding. According to the von Mises, or \(J_2\), criterion, a metal yields when the equivalent stress \(\sqrt{3/2}\,\norm{\bm s}\) reaches the yield strength. Here \(\bm s=\bm\sigma-\tfrac13\operatorname{tr}(\bm\sigma)\bm I\) is the deviatoric stress, the part that changes the shape of a volume element rather than its size; in a uniaxial tension test the equivalent stress equals the applied stress. Further straining is then partly plastic, and the yield strength rises with the accumulated plastic strain \(\kappa\), \(\dd\kappa=\sqrt{2/3}\,\norm{\dd\bm\varepsilon^p}\), which is called isotropic hardening. Hooke's law and the yield condition together read
\begin{equation}
 \bm\sigma=\mathbb C(T):\bigl(\bm\varepsilon(\bm u)-\alpha(T-T_0)\bm I-\bm\varepsilon^p\bigr),\qquad
 \sqrt{3/2}\,\norm{\bm s}\leq\sigma_y(T)+H(T)\kappa,
 \label{eq:wallmech}
\end{equation}
where \(\mathbb C(T)\) is the elastic stiffness tensor, formed from \(E(T)\) and \(\nu\), \(\sigma_y(T)\) the initial yield strength and \(H(T)\) the hardening modulus. While the inequality is strict the response is elastic and \(\bm\varepsilon^p\) does not change. When equality holds and loading continues, \(\bm\varepsilon^p\) grows in the direction of \(\bm s\) by the amount required to keep the stress at this limit. This is the theory of Sect.~\ref{sec:strip} without kinematic hardening; Simo and Hughes give a full account \cite{SimoHughes1998}. The equations are solved on trilinear hexahedra with full integration, and the material law is integrated by the backward-Euler radial return at every Gauss point, that is, at every point where an element evaluates its stress.

These equations explain why the wall bends after release. All three mechanical properties decrease with temperature (Table~\ref{tab:wallmech}), so the hot metal under the source is soft and yields in compression while its surroundings hold it in place. Heating from ambient to \(T_a\) produces a thermal strain of 0.0092, which exceeds the room-temperature yield strain \(\sigma_y/E=0.0077\). Metal that is prevented from expanding in one or two directions therefore yields. Equal restraint in all three directions would produce hydrostatic stress and no yielding. On cooling the same metal contracts, regains its strength and is restrained by the adjacent colder substrate. The resulting stresses are locked in until the fixture is released.

Two state rules complete the model. The first concerns birth. A new element is attached to nodes that have already moved, and without correction this earlier movement would count as strain of the new material. The internal variable \(\bm\varepsilon^p\) of a new element is therefore set to the strain of the most recently accepted displacement \(\bm u_{\rm last}\) at ambient temperature,
\begin{equation}
 \bm\varepsilon^p\leftarrow\bm\varepsilon(\bm u_{\rm last}),\qquad \kappa\leftarrow0 ,
 \label{eq:birthstate}
\end{equation}
so that new material is stress-free in the configuration it is born into. The second concerns annealing. At sufficiently high temperature the metal recovers and no longer retains the effect of its earlier plastic deformation. At any mechanical update, a Gauss point with \(T\geq T_a\) therefore becomes stress-free and restarts its history,
\begin{equation}
 \bm\varepsilon^p\leftarrow\bm\varepsilon(\bm u)-\alpha(T-T_0)\bm I,\qquad \kappa\leftarrow0,\qquad \bm\sigma=\bm 0 ,
 \label{eq:anneal}
\end{equation}
and its Newton tangent is \(10^{-6}\) times the local elastic tangent, which only stabilizes the iteration; the equilibrium residual uses the prescribed zero stress. After either reset, \(\bm\varepsilon^p\) contains the strain of the new stress-free configuration, whose trace need not vanish; only its later changes are plastic flow at constant volume. The mechanical equations are solved at every \(k\)-th time step, counted continuously through passes and dwells (\(k\) is called the stride; \(k=1\) in the base case), at every dwell end, at every cooling step and once after release. Newton's method takes full steps. If it does not converge within 30 iterations, the load step is restarted from the same state with a backtracking line search, which changes the iterates but not the equations that a converged step satisfies.

\paragraph{Sensitivity to the numerical settings.} The equations above define one physical wall, but a program can solve them only for a chosen mesh, a chosen time step and a chosen number of mechanical updates. Before any computed value is used as a reference, one must know how much of it belongs to the wall and how much to these three choices. We therefore solved the same wall, with the same material, heat input and release, for five numerical settings (Table~\ref{tab:wall}):
\begin{enumerate}
\item \emph{base}: the starting point, with an element edge of 1 mm, a time step of 0.1 s during the passes and a mechanical update after every time step.
\item \emph{time2}: the time step is halved during the passes and dwells, and the number of cooling steps is doubled. The mechanical equations, still solved after every step, are solved 121 instead of 61 times. Comparison with base shows the influence of the time step.
\item \emph{space2}: the element edge is halved, which gives eight times as many elements. Comparison with base shows the influence of the mesh.
\item \emph{both2}: the element edge is halved and the time steps are refined as in time2. Comparison with space2 shows whether the influence of the time step depends on the mesh.
\item \emph{stride4}: as base, but the mechanical equations are solved only after every fourth time step of the passes and dwells. This reduces the number of mechanical solutions from 61 to 25. It saved no time in our runs, because each solution then spans a larger change and the total number of Newton iterations rose from 179 to 240. Comparison with base shows the associated loss of accuracy.
\end{enumerate}
A quantity that hardly changes between the settings may be regarded as a property of the wall. A quantity that changes can serve as a reference only for a stated setting.
\begin{table}[tb]\caption{The same wall computed with five numerical settings. Edge: element edge. Step: time step during the passes; the dwell steps are halved with it, and the number of cooling steps is doubled. Update: number of time steps between mechanical updates during passes and dwells. \(P_1\) and \(P_2\): highest temperature among the 22 fixed observation times (not the highest temperature of the calculation, see text) at the wall--substrate interface and inside the substrate. Tip: vertical displacement of the free end after release. Bold: setting that differs from base.}\label{tab:wall}\centering\small
\begin{tabular}{@{}lrrrrrr@{}}\toprule Case & Edge (mm) & Step (s) & Update & \(P_1\) (K) & \(P_2\) (K) & Tip (mm)\\\midrule
\wallrows\bottomrule\end{tabular}\end{table}
\begin{figure}[tb]\centering\includegraphics[width=\linewidth]{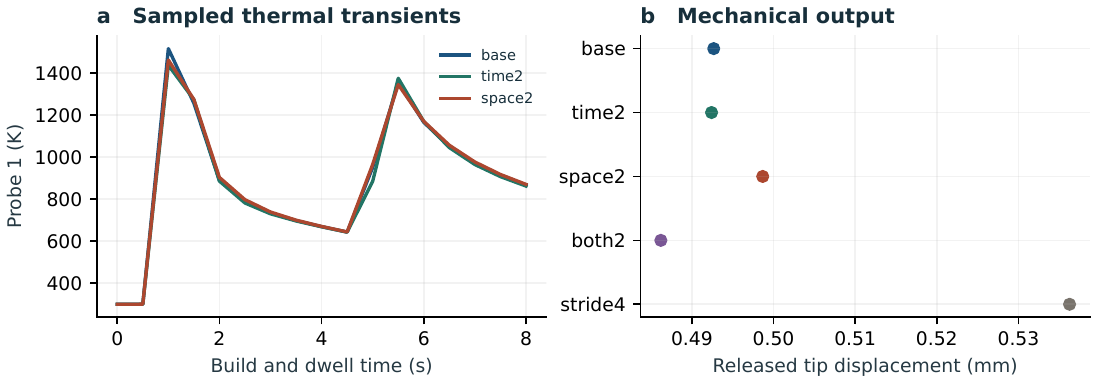}
\caption{The same wall computed with the settings of Table~\ref{tab:wall}. (a)~Temperature at the interface probe \(P_1\) at the fixed observation times for three settings; the two maxima belong to the passes of the two layers. (b)~Released tip displacement for all five settings. The spread of the points shows the sensitivity to the numerical settings; none of them is a reference value.}\label{fig:wall}\end{figure}

Table~\ref{tab:wall} and Fig.~\ref{fig:wall} show the results.
\begin{itemize}
\item \emph{Time step.} Refining it on the base mesh lowers the largest observed temperature at \(P_1\) by 79 K, whereas the tip changes by only \(-0.05\%\). The observed values must not be read as peak temperatures. The observation times are fixed, and \(P_1\) is hottest between two of them, at 1.10 s in the base case and at 1.15 s with the refined steps. Over all time steps the highest temperature at \(P_1\) is 1881.7 K in the base case and rises to 1927.4 K. The scored temperatures are thus values at stated times, and they are references for the declared mesh and time step only.
\item \emph{Mesh.} Halving the element edge lowers the largest observed temperature at \(P_1\) by 54 K and the highest over all time steps by 60 K. It raises the tip from 0.49268 to 0.49868 mm (\(+1.22\%\)).
\item \emph{Both.} On the finer mesh, the smaller time step lowers the tip by 2.50\%. The small effect on the base mesh was thus not evidence of convergence in time.
\item \emph{Mechanical updates.} Updating the mechanics only at every fourth step raises the tip to 0.53626 mm (\(+8.85\%\)), the largest change of all, while leaving the temperatures unchanged, as the one-way coupling requires. A comparison of temperatures would not reveal it.
\end{itemize}
The two independent thermal programs were compared in all five settings. Their largest normalized discrepancy was \(5.63\times10^{-11}\), which qualifies the probe temperatures as references for each fixed setting.

A four-level spatial refinement in Appendix~\ref{secA1} changes the tip by \(+1.22\%\), \(-0.58\%\) and \(+0.12\%\) per refinement, and the released level-1 tip lies 0.7\% below the level-4 value. These figures come from one implementation, so they indicate the size of the discretization error but cannot detect an error shared by every level. A tolerance for the released tip still requires an independently implemented activation, annealing and release calculation, so the scorer withholds it.

\section{Elastoplastic cantilever: a feasible design and a checkable derivative}\label{sec:design}
Topology optimization seeks the distribution of a limited amount of material within a prescribed region that maximizes a specified measure of structural performance. In the density-based formulation, the region is discretized into finite elements, each element is assigned a design variable that represents its material content, and the design variables are updated iteratively until no further improvement is obtained \cite{BendsoeSigmund2004}. The method is most firmly established for linear elastic structures, for which the usual objective is maximum stiffness at a given mass.

In a number of applications, however, inelastic deformation is an intended part of the structural function. Vehicle components dissipate the energy of a collision through permanent deformation, and topology optimization has been applied to increase their energy absorption \cite{Mayer1996}. Metallic yielding devices protect buildings against seismic loading through their own inelastic deformation, which limits damage to the main structure, and the shape of such devices has also been optimized \cite{Ghabraie2010}. The design of these components requires an elastoplastic analysis. Corresponding formulations have been developed since the 1990s \cite{Maute1998} and have since been extended to energy propagation in elastoplastic systems \cite{Nakshatrala2015}, finite strains \cite{Wallin2016}, cyclic loading \cite{Li2017cyclic}, large design spaces \cite{Granlund2024} and multiple constituent materials \cite{Jia2025}.

Plasticity complicates the verification of such designs in two respects. First, the performance measure depends on the entire loading path, so that a reported improvement can be confirmed only by repeating the analysis along that path. Second, gradient-based algorithms require the derivative of the performance measure with respect to every design variable, that is, its rate of change with the material content of each element. The evaluation of these derivatives by finite differences requires at least one additional nonlinear analysis per design variable. The adjoint method provides all of them at the cost of a single additional calculation. For a history-dependent material, however, this calculation must proceed backward through all load steps and must account for the dependence of each step on the plastic strains accumulated in the preceding ones. The derivation is correspondingly intricate, and the omission of individual terms is a plausible implementation error. Such an error does not necessarily interrupt the optimization: as shown in Sect.~\ref{sec:fcant}, an algorithm supplied with an incorrect derivative may still reach a feasible layout whose performance is close to the best known.

The present problem retains these features in a configuration small enough for repeated analysis. The design region is a cantilever of \(3\times1\) mm in plane strain with unit thickness, clamped along its left edge. The middle third of the right edge is displaced downward by 0.06 mm, which is sufficient to cause yielding, and is then partially returned to \(-0.03\) mm; horizontal motion of this edge is unconstrained. The two stages are divided into five and two equal displacement increments in the small case and into eight and four in the standard case. The objective, which is to be \emph{maximized}, is the work \(J\) performed by the boundary reactions along this path, subject to the constraint that at most half of the design region is occupied by material. With \(d_n\) the prescribed vertical displacement after increment \(n\) and \(V_n\) the resultant vertical reaction on the driven segment, the work is evaluated by the trapezoidal rule,
\[
 J=\sum_{n=1}^{N}\tfrac12\,(V_{n-1}+V_n)\,(d_n-d_{n-1}),
\]
where \(N\) is the number of increments; \(J\) is the area under the force--displacement curve of the driven segment. The work is signed, so that the energy returned by the structure during unloading is subtracted. Because the beam still carries load in the final state, \(J\) includes recoverable elastic energy and must not be interpreted as the dissipated energy alone. The restriction to small strains, a single material and a short loading path ensures that every submitted design can be reanalysed along the complete path.

\begin{figure}[tb]\centering\includegraphics[width=\linewidth]{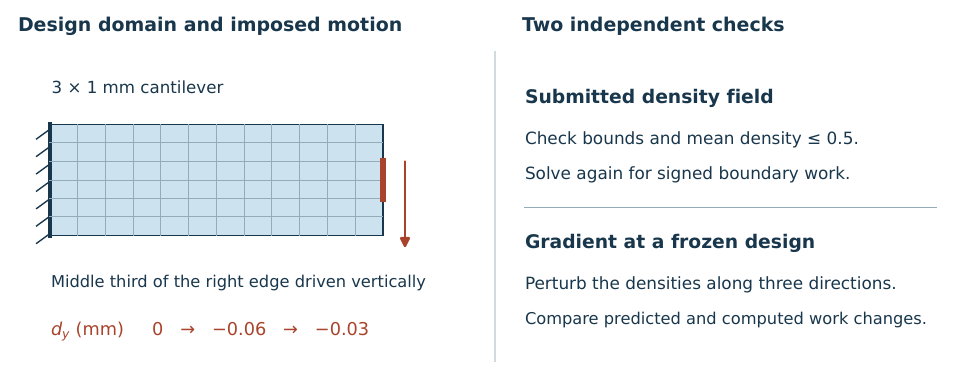}
\caption{Cantilever, driven boundary segment and displacement history. The grid illustrates elementwise design variables. Design quality is evaluated on the submitted field; directional derivatives are checked at a separate prescribed field common to all entrants.}\label{fig:designschem}\end{figure}

Figure~\ref{fig:designschem} distinguishes two questions that cannot be answered from the optimized layout alone: whether the submitted design achieves the reported work within the volume constraint, and whether a proposed derivative predicts the change of work under a small perturbation of the design. The first is addressed by forward reanalysis, the second by the analysis of neighbouring designs.
\begin{figure}[tb]\centering\includegraphics[width=\linewidth]{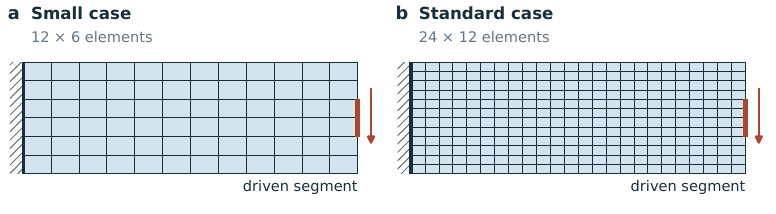}
\caption{Finite-element meshes of the cantilever: (a)~small case and (b)~standard case. The left edge is clamped. The thick bar marks the driven middle third of the right edge.}\label{fig:meshdesign}\end{figure}

Two meshes are used (Fig.~\ref{fig:meshdesign}). Each four-node element carries one design variable \(x_e\), which ranges from nearly void to solid. The design variables satisfy \(10^{-3}\leq x_e\leq1\) and \(\sum_e x_e/n_e\leq0.5\); the constraint is on the mean of the raw design. The constitutive law uses the filtered density \(\rho_i=\sum_jW_{ij}x_j\), where each row of \(W\) is proportional to \(\max(0,R-\ell_{ij})\) with centroid distance \(\ell_{ij}\) and \(R=1.5(3/n_x)\) mm, normalized to sum to one. \(W\) is therefore not symmetric. With \(r_0=10^{-3}\), the modulus and both hardening moduli scale by \(r_0+(1-r_0)\rho^3\) and the yield stress by \(r_0+(1-r_0)\rho^{2.5}\). At full density \(E=70\) GPa, \(\nu=0.30\), \(\sigma_y=200\) MPa, \(H_i=2\) GPa and \(H_k=1\) GPa; note that the two hardening moduli differ from those of the strip. Filtering controls spatial variation in density-based design \cite{Bourdin2001}. A perturbation is applied to the raw variables and then filtered, so the derivative below contains \(W^\top\). The filter radius scales with cell size, so each grid defines its own design problem.

\subsection{Design quality}
The first test concerns the outcome of an optimization. A program submits the material distribution that it has found, and the test determines whether this layout satisfies the limit on the amount of material and how much work it actually performs along the prescribed loading path. The work is recomputed independently of the submission and compared with that of the best design known for the same problem, because the true optimum is not available for a nonlinear problem of this kind.

\paragraph{Scoring of an entry.} An entry consists of the design variables \(x\) only; a value of the work stated by the submitter is ignored. The scorer proceeds in three steps:
\begin{enumerate}
\item \emph{Feasibility.} Every design variable must lie between \(10^{-3}\) and 1, and their mean must not exceed 0.5, apart from slacks of \(10^{-10}\) and \(10^{-6}\) that allow for rounding.
\item \emph{Reanalysis.} The elastoplastic equations are solved again for the submitted design along the complete loading path, which gives the work \(J(x)\) that the design actually performs. This is done with relative Newton tolerances of \(10^{-10}\) and \(10^{-11}\). The difference between the two results measures the numerical uncertainty of \(J(x)\) and enters the verdict as the allowance \(u\).
\item \emph{Comparison.} The work is compared with the work \(J_*\) of the best-known design through the relative shortfall
\[
 e=\max\Bigl[0,\ \frac{J_*-J(x)}{|J_*|}\Bigr],
\]
which is assessed against the 1\% tolerance by the verdict rules of Sect.~\ref{sec:verdict}. The comparison is one-sided: a design that performs more work than the best-known one has no shortfall and is not penalized.
\end{enumerate}

\paragraph{Best-known design.} The value \(J_*\) was obtained with an optimality-criteria method. In each update, material is added to elements in which it increases the work most effectively and removed from the others. A common multiplier, found by bisection, keeps the mean of the design variables at the limit, and no variable may change by more than a prescribed move limit. Starting from a uniform design with \(x_e=0.5\), the search was carried out in five stages with move limits of 0.1, 0.05, 0.02, 0.01 and 0.005 and with 40, 30, 30, 60 and 60 updates, respectively. Every intermediate design was reanalysed, and the best feasible one was retained. The result is \(J_*=0.15043\) N mm on the small grid and 0.21902 N mm on the standard grid. The last stage still raised the work by 1.16\% on the small grid but by only 0.12\% on the standard grid. The small-grid value in particular is therefore the best design known to us and not a certified optimum.

This long search replaced a weaker reference. A development version of the protocol took \(J_*\) from a short search with the same method, a fixed move limit of 0.1 and six updates on the small or twelve on the standard grid. Continuing the standard-grid search to 24 updates raised the work from 0.18719 to 0.20384 N mm (\(+8.9\%\)), and even optimizers with defective derivatives exceeded the short-search value (Sect.~\ref{sec:fcant}). The present values of \(J_*\) lie 22.0\% (small grid) and 17.0\% (standard grid) above those of the short search.

\paragraph{Results.} Table~\ref{tab:design} applies the scoring to the designs produced by these short searches. Each search was run in three variants, which differ only in how accurately and from which starting point the elastoplastic equations are solved during the optimization:
\begin{itemize}
\item \emph{tight}: every load step is solved to a relative tolerance of \(10^{-9}\), starting from the displacement of the preceding load step;
\item \emph{warm}: the same tolerance, but each load step starts from the displacement found at that step for the preceding design, which reduces the number of Newton iterations;
\item \emph{inexact}: as warm, but with a looser tolerance while the design still changes strongly, which reduces the computational effort further.
\end{itemize}

Three observations follow. First, the tight and warm variants give the same work to all digits shown, as they should, because the starting point of a converged calculation must not influence its result. Second, all six designs are feasible but fall 12--18\% short of the best-known work and fail the 1\% criterion. This is the correct verdict: the programs contain no known error, but the searches were stopped long before the design had settled. For comparison, the uniform starting design falls 73.2\% short on the standard grid. Third, on the standard grid the inexact variant performs 3.3\% more work than the tight one. A less accurate search can thus arrive at a better design by a different route, which is why the comparison is one-sided and refers to the work achieved and not to the accuracy of the search. A passing verdict accordingly certifies that a design is feasible and that its work lies within the tolerance of the best-known design; it does not certify optimality.
\begin{table}[tb]\caption{Designs obtained by short searches (six updates on the small grid, twelve on the standard grid), scored against the best-known design. The variants are described in the text. Mean of \(x\): average of the design variables, limited to 0.5. \(J\): work performed by the design along the loading path, recomputed by the scorer. \(J_*\): work of the best-known design. Shortfall: \(100(J_*-J)/J_*\); an entry passes at 1\% or less.}\label{tab:design}\centering\small
\begin{tabular}{@{}llrrrrl@{}}\toprule Grid & Variant & Mean of \(x\) & \(J\) (N mm) & \(J_*\) (N mm) & Shortfall (\%) & Verdict\\\midrule
\designrows\bottomrule\end{tabular}\end{table}

\subsection{Derivative at a fixed design}
The second test concerns the derivative that guides the optimization, and no optimization is performed. The material distribution is prescribed and held fixed, and the program under test supplies the derivative of the work \(J\) with respect to all design variables. The distribution is then altered slightly in a prescribed manner, the work is recomputed by a complete forward analysis, and the observed change is compared with the change that the derivative predicts. For a correct derivative the discrepancy decreases with the square of the size of the alteration, provided that \(J\) varies smoothly, whereas for a derivative that is wrong in the direction of the alteration it decreases only in proportion to that size. The test therefore reveals an error that a satisfactory final layout may conceal.

\paragraph{Computation of the derivative.} The derivative sought is the vector \(\nabla_xJ\), whose entries state how much the work \(J\) changes per unit change of each design variable. The adjoint method computes it as follows. Let \(u_n\) be the nodal displacements at load step \(n\) and \(z_n\) the internal state of the material, that is, the plastic strains and hardening variables at all Gauss points. Equilibrium at step \(n\) is written \(F_n(u_n,z_{n-1},\rho)=0\), and the plasticity update is written \(z_n=Z_n(u_n,z_{n-1},\rho)\), where \(\rho\) is the filtered density. The contribution of the reaction at step \(n\) to the work is denoted \(j_n\), so that \(J=\sum_nj_n\). The backward calculation then reads
\begin{align}
 K_n^\top\lambda_n &=-\partial_{u_n}j_n-(\partial_{u_n}Z_n)^\top\mu_n,\\
 \mu_{n-1}&=\partial_{z_{n-1}}\{j_n+\lambda_n^\top F_n+\mu_n^\top Z_n\},\\
 \nabla_xJ&=W^\top\sum_n \partial_{\rho}\{j_n+\lambda_n^\top F_n+\mu_n^\top Z_n\},
\end{align}
where \(K_n\) is the tangent stiffness at step \(n\). Two auxiliary, or adjoint, quantities appear. The vector \(\lambda_n\) expresses how strongly the work responds to a disturbance of equilibrium at step \(n\). The vector \(\mu_n\) expresses how strongly it responds to a change of the internal state that step \(n\) passes on to step \(n+1\). Nothing follows the last step, so \(\mu_N=0\). The first equation then gives \(\lambda_N\), the second \(\mu_{N-1}\), and the calculation continues backward to the first step. The third equation collects the direct influence of the density at every step and converts it, through the filter matrix \(W\), into derivatives with respect to the design variables. The term with \(\mu_n\) exists only because the material remembers its history, and it is the term most easily lost. This recursion follows the sensitivity analysis of transient problems with internal variables by Michaleris et al.\ \cite{Michaleris1994}. The reference program evaluates the local derivatives by automatic differentiation in reverse mode and obtains each \(\lambda_n\) from one sparse linear solve.

\paragraph{Test of the derivative.} The test uses a prescribed design \(x\) whose variables lie well inside their limits, and three prescribed directions \(d_i\), each of which specifies a pattern of small changes of all design variables. Let \(g\) be the derivative submitted by the program under test. If it is correct, a change of the design by \(h\,d_i\) alters the work by approximately \(h\,g^\top d_i\). The actual change is obtained without any derivative, by solving the complete loading path again for the designs \(x\pm h\,d_i\) with an equilibrium tolerance of \(10^{-12}\). Six sizes \(h\) are used, from \(2\times10^{-3}\) to \(6.25\times10^{-5}\), each half the preceding one. For every direction, two criteria must be met:
\begin{enumerate}
\item \emph{Value.} The predicted rate \(g^\top d_i\) must agree within 1\% with the centred difference
\[
 D_h=\frac{J(x+h\,d_i)-J(x-h\,d_i)}{2h}
\]
at the smallest \(h\). The uncertainty of \(D_h\) is estimated from its change between the two smallest sizes and enters the verdict as the allowance \(\max\{10^{-8},\,2|D_h-D_{2h}|/\max(|D_h|,10^{-8}|J(x)|)\}\).
\item \emph{Rate of decrease.} The remainder
\[
 r(h)=\bigl|J(x+h\,d_i)-J(x)-h\,g^\top d_i\bigr|,
\]
that is, the part of the change that the derivative does not predict, must decrease in proportion to \(h^2\). On logarithmic axes this is a line of slope 2, and the slopes over the two finest intervals must lie between 1.8 and 2.2. An incorrect derivative leaves an error proportional to \(h\) and hence a slope of 1. Farrell et al.\ use the same criterion to verify adjoints of time-dependent finite-element programs \cite{Farrell2013}.
\end{enumerate}
Several sizes are needed for two reasons. If \(h\) is large, the change of design can cause additional material points to yield or cease to yield, \(J\) then no longer varies smoothly, and the slope of 2 is lost. If \(h\) is very small, the remainder approaches the rounding error of the computer; in that case the scorer reports the comparison as unresolved instead of passed.
\begin{figure}[tb]\centering\includegraphics[width=\linewidth]{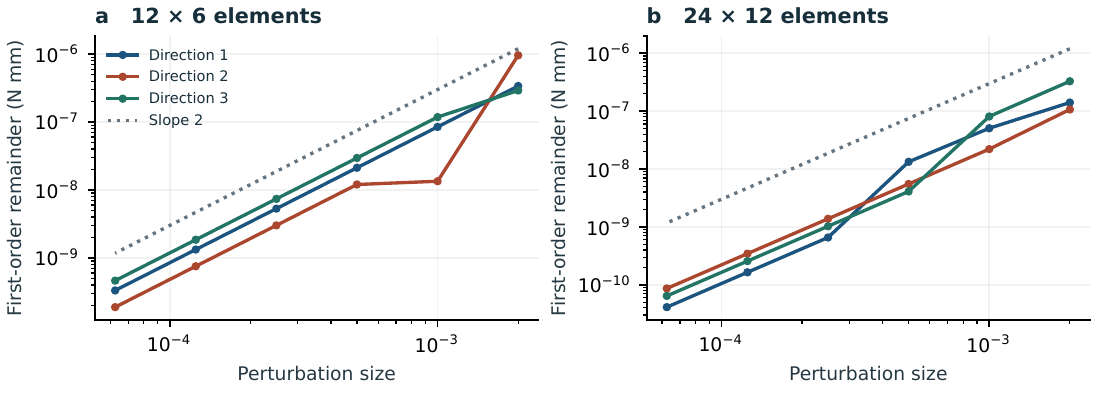}
\caption{Test of the derivative of the work \(J\) at the fixed designs. Each curve shows the remainder \(r(h)\), the part of the change of \(J\) that the submitted derivative does not predict, against the size \(h\) of the perturbation, for one direction. A correct derivative gives a line parallel to the dotted line of slope 2. Some of the larger perturbations depart strongly from this slope; the verdict uses the two finest intervals in each direction.}\label{fig:gradient}\end{figure}
\begin{table}[tb]\caption{Derivative of the work \(J\): results of the correct program. Error: largest relative discrepancy between \(g^\top d_i\) and \(D_h\) over the three directions (criterion 1). Slope: range of the observed slopes over the three directions and the two finest intervals (criterion 2; the expected value is 2). Replay: number of load steps whose internal state must be computed again during the backward calculation if only the initial and final states are stored.}\label{tab:gradient}\centering\small
\begin{tabular}{@{}lrrr@{}}\toprule Grid & Error & Slope & Replay\\\midrule
\gradientrows\bottomrule\end{tabular}\end{table}

\paragraph{Results.} Figure~\ref{fig:gradient} and Table~\ref{tab:gradient} show the results for the correct program. On both grids the predicted and computed rates of change agree to better than \(10^{-8}\), and the slopes over the two finest intervals equal 2 to within \(10^{-4}\). At larger \(h\) some curves depart from the slope of 2 because the perturbation changes the set of yielding points.

The test has a limited scope. The prescribed distributions serve this test only; their means, 0.509 on the small and 0.501 on the standard grid, lie slightly above the limit of the optimization problem, which plays no role here. The test examines the derivative along three directions only and does not check each of its entries. A complete check by centred differences on the standard grid, with 288 design variables, would require 576 solutions of the whole loading path, compared with 36 for the three directions. Finally, the backward calculation needs the internal state of every load step, which can be stored or, to save memory, computed again from a stored earlier state. The release repeats the calculation with four different storage intervals, and the resulting derivatives agree to machine precision.

\section{Elastic control with a manufactured solution}\label{sec:square}
Many engineering and biological structures have an elastic stiffness that varies continuously from point to point. In functionally graded materials the composition is varied deliberately, for example between a metal and a ceramic, in order to combine the properties of both constituents \cite{Birman2007}. In bone the stiffness follows the local mineral density, and patient-specific finite-element models assign it from computed-tomography images \cite{Helgason2008}. In all such analyses the program must decide how the varying stiffness is represented within each element, for instance by a single value or by a value at every integration point. This choice affects the accuracy of the computed stresses and strains \cite{Kim2002,Helgason2008}, and an error in it is difficult to recognize, because the computed displacement field remains smooth and plausible.

The present problem isolates this situation in its simplest form: a square plate that is clamped along all edges, has a smoothly varying elastic modulus and is loaded by a distributed body force. It also serves as the control of this study, in the sense in which the term is used for experiments. The four preceding problems involve contact, plasticity or a growing domain, and their response depends on the loading history or on a nonlinear condition. The square has none of these features, so that a discrepancy can originate only from the discretization or from its implementation. If a verification procedure gave unreliable verdicts here, its verdicts on the more complex problems could not be trusted.

An analytical solution is generally not available when the modulus varies in both directions. The problem is therefore constructed in reverse by the method of manufactured solutions: the displacement field is chosen first, and the body force that produces it is derived by inserting this field into the equilibrium equations. The exact solution is then known by construction. This makes it possible to compare the two tracks of Sect.~\ref{sec:terms} directly, because they pose different questions and can give different, equally correct answers. A numerically accurate solution on a coarse mesh can pass the closed comparison, which asks whether the prescribed discrete problem was solved, and fail the continuum comparison, which asks whether the result is close to the exact solution. Conversely, a different but valid discretization can fail the closed comparison and pass the continuum one.

On the unit square \(0\leq x,y\leq1\), in dimensionless form, the displacement \(u\) and the elastic modulus \(E\) are chosen as
\begin{equation}
 s=\sin(\pi x)\sin(\pi y),\quad u=(s,\gamma s),\quad
 E=\exp[\alpha\sin(2\pi x)\cos(2\pi y)],\quad \nu=0.3 .
\end{equation}
The function \(s\) vanishes on all four edges, so that the clamped condition is satisfied. The constant \(\gamma\) is the ratio of the vertical to the horizontal displacement, and \(\alpha\) controls how strongly the modulus varies. The mild field has \((\alpha,\gamma)=(0.35,0.50)\) and the strong field \((1.05,-0.65)\); between its smallest and largest values the modulus changes by a factor of 2.0 and 8.2, respectively. The square is in plane strain, and \(\mu\) and \(\lambda\) are the Lam\'e moduli that follow from \(E(x,y)\) and \(\nu\). Equilibrium then requires the body force
\[
 f=-\nabla\mathbin{\cdot}\bigl[2\mu\,\varepsilon(u)+\lambda\,\operatorname{tr}(\varepsilon(u))\,I\bigr],
\]
where \(\varepsilon(u)\) is the strain and \(I\) the identity tensor. A program receives \(E\), \(\nu\) and \(f\) and must recover \(u\). It solves the usual weak form, in which the internal virtual work equals the virtual work of \(f\) for every admissible displacement that vanishes on the boundary. Within each field the exact displacement and the load are the same for all meshes.

\begin{figure}[tb]\centering\includegraphics[width=\linewidth]{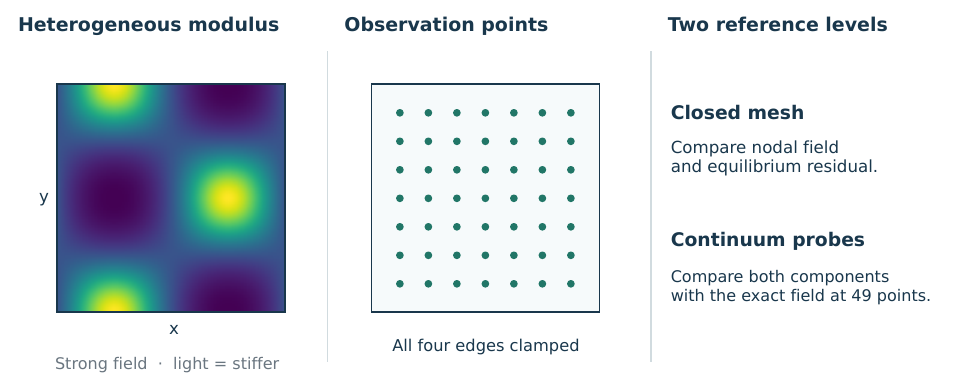}
\caption{Clamped unit square. The left panel shows the strong modulus field, lighter shading indicating a higher modulus. The middle panel shows the 49 physical sampling points shared by all meshes. The two comparisons use different targets on the same computed displacement.}\label{fig:squareschem}\end{figure}

Manufactured solutions are an established verification method because the error can be measured directly as the mesh is refined \cite{Roache2002}. Aycock et al.\ used them to verify the elastostatic response of a commercial finite-element program \cite{Aycock2020}, and Cox showed that the choice between a classical and a manufactured reference changes the interpretation of a convergence study \cite{Cox2018}. A varying modulus makes the test more demanding: the body force then contains the spatial derivatives of the modulus as well as those of the displacement, and a program that omits the former solves a different problem. Figure~\ref{fig:squareschem} shows the modulus and the points at which the results are compared.
\begin{figure}[tb]\centering\includegraphics[width=\linewidth]{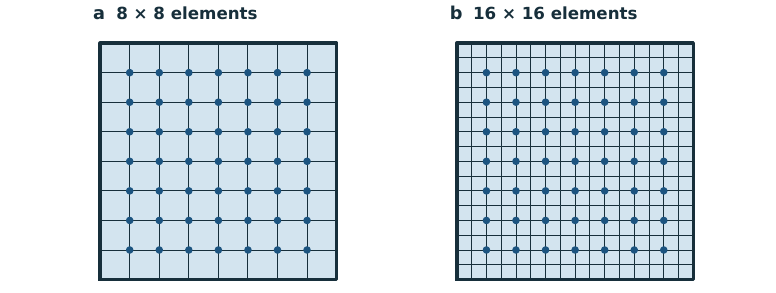}
\caption{The two coarsest meshes of the elastic square, (a)~\(n=8\) and (b)~\(n=16\). The dots are the 49 sampling points, whose positions are the same for every mesh.}\label{fig:meshsquare}\end{figure}

The square is divided into \(n\times n\) equal elements with \(n=8\), 16, 32 or 64 (Fig.~\ref{fig:meshsquare}). The two tracks are defined as follows.

\paragraph{Closed track: was the prescribed discrete problem solved?} The discretization is specified completely. The elements are bilinear with two Gauss points per direction. The modulus is constant within each element and equals the exponential of the mean of \(\log E\) at its four corners. The load on each interior node is \(h^2f(x_i)\), where \(h\) is the element edge and \(x_i\) the position of the node. The reference is the common result of two programs, one with an element matrix assembled by hand and one written independently with scikit-fem; because both use the prescribed modulus and loads, their agreement tests the assembly and the solution of the equations. The scorer compares the nodal displacements and applies two further checks. The displacement must vanish on the boundary, and the submitted displacement \(u\) must satisfy the discrete equations \(Au=b\), with \(A\) the stiffness matrix and \(b\) the load vector, to a relative residual \(\norm{b-Au}/\norm b\leq10^{-8}\).

\paragraph{Continuum track: how close is the result to the exact solution?} Any discretization is permitted. Both displacement components are compared with the exact solution at 49 fixed points, \(x\) and \(y\) each taking the values \(1/8,2/8,\ldots,7/8\), at which the result of any mesh can be evaluated. For the prescribed bilinear discretization we additionally report the relative \(L^2\) error, which measures the discrepancy over the entire square and not only at the 49 points.

\paragraph{Results for the prescribed discretization.} Table~\ref{tab:elastic} gives both error measures for the four meshes and the two modulus fields. Each doubling of \(n\) reduces the errors by a factor of about four, as expected for a second-order method; for the strong field the error over the square falls from 4.58\% to 0.0721\% in three doublings. The first row illustrates the difference between the tracks. For the strong field at \(n=8\) the discrete equations are solved correctly and the closed track passes, but the result differs from the exact solution by 6.7\% at the probe points and fails the 1\% tolerance of the continuum track. Both verdicts are correct: the program is right, and the mesh is too coarse.

\paragraph{A different discretization.} To test the continuum track with a program that does not follow the prescribed discretization, we wrote a third solver. It reads only the case file and uses quadratic triangles on meshes whose interior nodes are displaced at random. The modulus and the body force are evaluated at the integration points, and the body force was derived separately from the exact displacement; at \(10^5\) random points the two expressions differ by less than \(10^{-14}\) of the largest value. Its errors at the probe points pass at 1\% from four cells per side upward (Table~\ref{tab:ptwo}). The closed track would reject this solver by construction, because it solves a different, though equally valid, discrete system.
\begin{table}[tb]\caption{Elastic square with the prescribed bilinear (Q1) discretization on \(n\times n\) elements: error relative to the exact solution in percent. Field: relative \(L^2\) error over the square. Probes: relative error at the 49 fixed points, which the continuum track assesses against a tolerance of 1\%.}\label{tab:elastic}\centering\small
\begin{tabular}{@{}rrrrr@{}}\toprule & \multicolumn{2}{c}{Mild field} & \multicolumn{2}{c}{Strong field}\\
\(n\) & Field & Probes & Field & Probes\\\midrule
\elasticrows\bottomrule\end{tabular}\end{table}
\begin{table}[tb]\caption{Elastic square with quadratic triangles on randomly perturbed meshes of \(n\) cells per side (\(2n^2\) triangles): relative error at the 49 fixed points in percent. All entries pass the continuum track at 1\%.}\label{tab:ptwo}\centering\small
\begin{tabular}{@{}rrr@{}}\toprule \(n\) & Mild field & Strong field\\\midrule
\ptworows\bottomrule\end{tabular}\end{table}

\section{Comparison with an external finite-element library}\label{sec:fenicsx}
All solvers described so far were written for this study. If they shared a misinterpretation of a problem, a comparison among them would not reveal it. As a first step beyond this limitation, the two problems with exact solutions, the annuli and the elastic square, were also solved with DOLFINx 0.10.0, the computational library of the FEniCSx project, which was developed independently of this work. The purpose is not to test DOLFINx but to establish whether the specifications and the scorer can be used with a program that has a different origin.

\paragraph{Set-up.} The scripts that call the library are released with the data and read only the case files.
\begin{itemize}
\item \emph{Elastic square.} The equations are solved on triangles with linear or quadratic shape functions (degree one or two). The library derives the body force symbolically from the exact displacement and modulus, so that this quantity is obtained in a third, independent way.
\item \emph{Annuli.} DOLFINx assembles the axisymmetric plane-stress stiffness and the thermal load on separate one-dimensional meshes of the two annuli. A short iteration determines at every step whether the interface is open or closed and, if it is closed, the contact pressure.
\end{itemize}
Each problem was solved with 4, 8, 16 and 32 cells per side or elements per annulus, since the continuum track leaves the mesh and the element degree to the user. The author ran the scripts natively on a desktop computer with an Intel Core i7-13700K processor (16 cores, 24 hardware threads, 3.4 GHz base clock of the performance cores) and 16 GB of memory under Windows 11 (build 22631) with Python 3.12.16. Each submission ran as a single serial process, and no GPU was used.

\begin{figure}[tb]\centering\includegraphics[width=\linewidth]{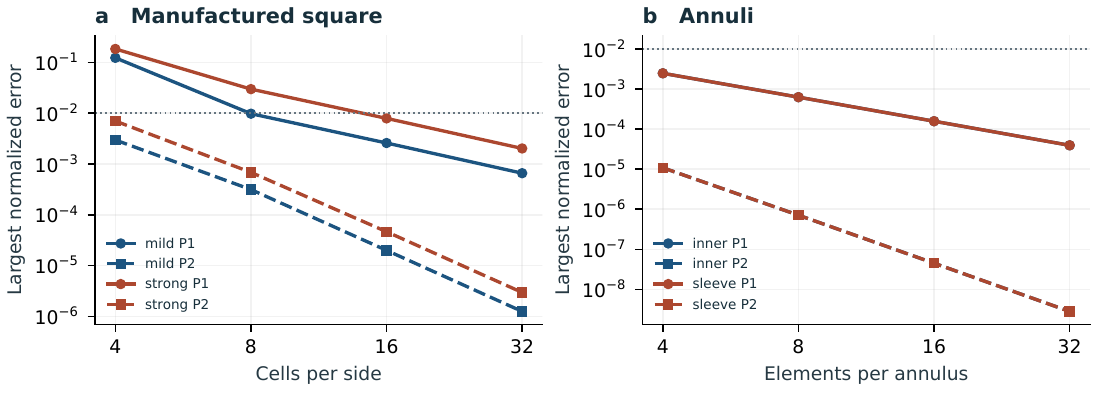}
\caption{Error of the DOLFINx programs against mesh resolution: (a)~elastic square, (b)~annuli. Points above the dotted line, which marks the 1\% tolerance, fail. In (b) the results for the two loading paths overlap.}\label{fig:fenicsx}\end{figure}

\paragraph{Annuli.} Table~\ref{tab:fenicsx} and Fig.~\ref{fig:fenicsx} report all 32 submissions. Every annulus submission passed on both loading paths, including the conditions on the signs of pressure and gap. With linear elements the errors coincide with those of our own radial solver at every resolution (\(2.47\times10^{-3}\) at four elements and \(3.94\times10^{-5}\) at 32), as expected when the same discretization is assembled by different code. With quadratic elements the error falls by a factor of about sixteen per doubling and reaches \(2.8\times10^{-9}\).

\paragraph{Elastic square.} Quadratic triangles passed at every resolution. Linear triangles failed in three cases, namely at four cells per side for the mild field and at four and eight cells for the strong field, where the error at eight cells is 3.0\%. In exactly these cases the discretization error exceeds the tolerance. The failures are therefore correct verdicts on the accuracy of a coarse mesh and do not indicate a defect. At the finer resolutions the error falls by factors of about 3.8 (linear) and 15 (quadratic) per doubling, which is consistent with second- and fourth-order convergence. Fourth order is higher than the third order normally expected of quadratic elements for displacements; it reflects superconvergence, that is, exceptional accuracy at the probe points, which coincide with mesh vertices for \(n\geq8\).

\paragraph{Significance.} The two problems with exact solutions can thus be scored across independently developed implementations. The conclusion is limited in one respect: the library is independent of this study, but the scripts that use it were written for it. Scoring a program that is maintained and run by another group remains future work.
\begin{table}[tb]\caption{Results of the DOLFINx programs on the continuum track. Each entry is the largest normalized error over the compared quantities (2.5e-03 denotes \(2.5\times10^{-3}\), that is, 0.25\%), followed by the verdict at 1\% (P pass, F fail). Columns: 4, 8, 16 and 32 cells per side (square) or elements per annulus (annuli). Deg.: P1 linear, P2 quadratic elements. The left block refers to the mild field or the inner-heating path, the right block to the strong field or the sleeve-heating path.}\label{tab:fenicsx}\centering\scriptsize\setlength{\tabcolsep}{1.6pt}
\begin{tabular}{@{}llrrrrrrrr@{}}\toprule & & \multicolumn{4}{c}{Mild field / inner path} & \multicolumn{4}{c}{Strong field / sleeve path}\\
Problem & Deg. & 4 & 8 & 16 & 32 & 4 & 8 & 16 & 32\\\midrule
\fenicsxrows\bottomrule\end{tabular}\end{table}

\section{Fault injection}\label{sec:faults}
The preceding sections showed that correct programs pass, provided that the mesh is fine enough on the continuum track and the search long enough for a design. This alone does not show that the checks are useful, because a check that passes every program would give the same result. The decisive question is whether a check fails when the program is wrong. Fault injection, known in software engineering as mutation testing \cite{JiaHarman2011}, answers it by experiment: a known error is introduced into a correct program, the program is run, and it is recorded whether the check detects the error.

Here each error, or \emph{defect}, is a single plausible change to an otherwise correct solver, such as a missing factor in a hardening rate or a contact state that is switched one step late. The defective solver is run on a released case, and its output is assessed in two ways: by the unmodified scorer and by simpler checks that an analyst might apply instead, such as a comparison of the final displacement. A check \emph{detects} a defect when it fails the defective submission, and it \emph{misses} the defect when it passes that submission. Section~\ref{sec:fcount} explains how the defects were counted, Sects.~\ref{sec:fannuli}--\ref{sec:felastic} report the results problem by problem, and Sect.~\ref{sec:fsummary} summarizes them. Each defect has a label consisting of a letter for the problem and a number; the number 0 denotes the defect-free control.

\subsection{Design and counts}\label{sec:fcount}
The defects were introduced into copies of the reference programs, and every defective run was submitted as a complete record to the unmodified scorer with the tolerance \(\varepsilon=0.01\). Each defect is a change that a competent programmer could plausibly make. Three different counts must be distinguished (Table~\ref{tab:fcount}).
\begin{enumerate}
\item \emph{Distinct defects: 19.} Eighteen are changes of the source code. The remaining one (D1) involves no code: the uniform starting design is submitted as if it were an optimized one.
\item \emph{Combinations of defect and problem: 23.} The four defects in the derivative are used twice, once in the derivative test (G1--G4) and once to drive an optimization whose resulting design is then scored (D2--D5).
\item \emph{Submissions: 29.} The defects of the annuli and the strip were run on both loading paths.
\end{enumerate}

Each submission has one designated track: continuum for the annuli, thermal for the wall and closed for all others. On this track, 24 submissions failed and five passed; the five that passed are examined individually below. The elastic submissions were also scored on the continuum track, and the wall submissions on the mechanical track, where the verdict is withheld. Eight defect-free controls were run for comparison, together with one legitimate variant of the strip solver (S4), which uses a different tangent in the Newton iteration and should therefore pass. These additional runs are not included in the counts.

The defects were chosen for this study and are not a sample of errors found in practice. The counts therefore describe this experiment only. They are not probabilities of detection and do not indicate how often such defects occur in practice.
\begin{table}[tb]\caption{Composition of the fault study. Submissions equal defects times loading paths. Verdicts: result on the designated track (F fail, P pass, W withheld). The four defects in the derivative appear under both Gradient and Design, so that the total of 23 combinations corresponds to 19 distinct defects.}\label{tab:fcount}\centering\footnotesize
\begin{tabularx}{\linewidth}{@{}Yrrrll@{}}\toprule Problem & Defects & Paths & Submissions & Verdicts & Other track\\\midrule
\fcountrows\bottomrule\end{tabularx}\end{table}

\subsection{Annuli: final displacement, histories and sign conditions}\label{sec:fannuli}
Three defects were introduced into the contact calculation of the annuli:
\begin{itemize}
\item R1: the decision whether the interface is open or closed is applied one station too late;
\item R2: the interface separates only when the pressure falls below \(-5\) MPa, so that the surfaces can adhere to each other;
\item R3: the material law for plane strain is used instead of that for plane stress.
\end{itemize}
Table~\ref{tab:fannuli} compares three checks of the results: the final exterior displacement, the complete histories, and the signs of pressure and gap.

\paragraph{Final displacement.} This check compares the exterior displacement at the last station. Its reference value is exactly zero and cannot serve as its own scale. The discrepancy is therefore divided by the norm of the reference displacement history, which is \(1.81\times10^{-3}\) mm on the inner-heating path and \(5.93\times10^{-3}\) mm on the sleeve-heating path. Five of the six defective submissions returned the correct final value exactly, with a difference of 0.0 in the records.

The reason is structural and not a coincidence. At the last station both temperature rises have returned to zero and the interface is open. A program that also treats it as open then solves a system without load and obtains zero displacement. Because the response is reversible, that is, determined by the current temperatures alone, no earlier error can alter this result. The only exception is R1 on the inner-heating path. There the station before the last one is closed, the defect keeps the interface closed at the last station, and the calculation ends with a tensile interface pressure of 51.7 MPa and an exterior displacement of \(-1.65\times10^{-3}\) mm, or 91\% of the scale. On the sleeve-heating path the interface opens one station earlier, and the same defect leaves the final value exact. Whether the final displacement reveals this defect thus depends on the loading path.

\paragraph{Histories.} The histories of pressure, gap and displacement failed all six defective submissions. The largest discrepancy of each run, listed in the table, ranges from 1.46\% to more than 100\%.

\paragraph{Signs of pressure and gap.} Two surfaces in frictionless contact can neither pull on each other nor overlap, and wherever a gap exists the pressure must vanish. These conditions failed four of the six submissions. R1 produced tensile pressure and overlap, with gaps down to \(-1.6\times10^{-3}\) mm, and R2 produced tensile pressures of up to 0.83 and 2.07 MPa on the two paths. The conditions require no reference solution. This is valuable for R2, whose history discrepancies of 1.46\% and 3.56\% exceed the tolerance only moderately. R3 violated no sign condition, because it solves a consistent contact problem with the wrong material law. It was detected only by the histories: it changed the pressure by more than 100\% and the gap by 12--13\%.
\begin{table}[tb]\caption{Annuli with 16 elements per annulus: discrepancies in percent and verdicts at 1\% (P pass, F fail). Each entry gives the inner-heating path, then the sleeve-heating path. Final \(u_r(c)\): exterior displacement at the last station, divided by the norm of its reference history; 0 means exactly zero. Histories: largest discrepancy among the histories of pressure, gap and displacement. Signs: pressure and gap nonnegative and their product zero. Released: verdict of the scorer, which requires both the histories and the signs to pass.}\label{tab:fannuli}\centering\small
\begin{tabularx}{\linewidth}{@{}lYllll@{}}\toprule ID & Seeded change & Final \(u_r(c)\) & Histories & Signs & Released\\\midrule
\fannulirows\bottomrule\end{tabularx}\end{table}

\subsection{Strip: loading station, path and normalization}\label{sec:fstrip}
Three defects were introduced into the plasticity model of the strip. All of them concern hardening, that is, the way in which the material remembers its previous plastic deformation (Eq.~\eqref{eq:j2}):
\begin{itemize}
\item S1: the backstress grows at a rate that is too large by the factor \(3/2\);
\item S2: the accumulated plastic strain \(\kappa\), and with it the isotropic hardening, grows at a rate that is too large by the factor \(\sqrt{3/2}\);
\item S3: the isotropic modulus \(H_i\) and the kinematic modulus \(H_k\) are exchanged.
\end{itemize}
In S1 and S2 only the stored variable is changed; the plastic strain increment is computed with the formula of the correct program. The variant S4 uses a different tangent in the Newton iteration. It changes the way to the solution but not the solution, and should pass.

\paragraph{Three ways to compare the same forces.} The forces on the right edge were recorded at 17 stations along the path (Fig.~\ref{fig:strip}). Table~\ref{tab:fstrip} applies three checks to these records.
\begin{enumerate}
\item \emph{First leg}: the forces at the end of the first straight segment (station 4, point 1), before the direction of motion changes, each divided by its reference value there. On each path one of the two forces is zero at this station except for rounding (below \(10^{-10}\) N). Forces below \(10^{-9}\) N are not compared.
\item \emph{End of path}: the forces at the last station (station 16, point 4), each divided by its reference value there.
\item \emph{Full history}: for each of the two forces, the norm of the discrepancy over all 17 stations divided by the norm of the reference history, and in addition the relative discrepancy of the total work \(W_{\rm obs}\). This was the only check in the development version of the scorer.
\end{enumerate}
The forces at the end of the path detected all three defects on both paths. The forces at the end of the first leg detected none of them: the largest change was 0.60\%.

\paragraph{Why the first leg is not sufficient.} The exchange of the two moduli (S3) provides the clearest explanation. Isotropic hardening enlarges the range of stresses in which the material remains elastic, whereas kinematic hardening shifts this range. As long as the material is loaded in one direction only, both have the same effect: the stress required for further plastic flow rises. The equations confirm this. If the direction of plastic flow \(\bm n\) is constant, Eq.~\eqref{eq:j2} gives the backstress \(\bm\beta=\sqrt{2/3}\,H_k\kappa\,\bm n\), and the yield condition gives
\[
 \bm s=\sqrt{2/3}\,[\sigma_{y0}+(H_i+H_k)\kappa]\,\bm n .
\]
Only the sum of the two moduli appears, and the exchange does not alter the sum. Along the first leg the local loading is close to this ideal case. The largest remaining change, \(2.7\times10^{-5}\) relative, reflects slight changes of the flow direction inside the heterogeneous cell.

The equivalence ends when the direction of loading changes. On reversal, a material with a shifted elastic range yields earlier than one with an enlarged range, and the forces at the end of the path differ by 26.39\% and 11.28\%. The diagnostic value of the strip therefore lies in the segments after the change of direction and the reversal. Loading of this kind has also been treated as a separate case in studies of the numerical integration of elastoplastic models \cite{Sotolongo1986}.

\paragraph{Why the full history is not sufficient.} S2 illustrates a different limitation, which concerns the scale and not the station. This defect changed the forces at the end of the path by 3.67\% and 1.63\%, but the full-history measure by only 0.41\% and 0.39\%. The development version of the scorer, which relied on that measure, therefore passed both S2 submissions. The numbers for the X-first path explain the result. The horizontal force at the end changes by 0.76 N. Compared with its reference value of 20.8 N, this is a clear error. The norm of the entire force history, however, is 1019 N, because it is dominated by peak forces near 390 N, and relative to this scale the same 0.76 N amounts to only 0.075\%. Large forces earlier in the history thus conceal an error at its end.

The released scorer therefore assesses the final values of both forces separately, in addition to the histories, and fails both S2 submissions. The defect-free controls and S4 still pass, with discrepancies of the order of \(10^{-8}\) or less.

\paragraph{A test with recorded predictions.} The final values were added after S2 had exposed the weakness. That the revised scorer detects S2 is consequently not independent evidence of its quality. For this reason a further test was performed with the scorer unchanged and with the inclusion layout L2, which the fault study had not used (Table~\ref{tab:fpros}). Before any calculation was run, the exact versions of the scorer and the input files, a new defect and its physical rationale, the predicted outcome of every check and the criterion for acceptance were recorded in the version history of the project. That history is not public, and the test was not registered with a third party. The text of the predictions is part of the release.

The new defect (P1) sets the stored backstress to zero at every material point that responds elastically in a given step. Plastic steps remain exact, and the memory of the material is lost whenever a point responds elastically, on unloading as well as on reloading, a situation that S1--S3 do not address. All predictions were confirmed. The forces at the end of the first leg agreed with the control to the printed precision, the forces at the end of the path changed by 53.10\% and 14.23\%, and the full-history measure failed only narrowly. The defect S2, repeated on layout L2, again passed the full-history measure (0.44\%) and failed at the end of the path (6.68\% and 1.97\%). The test was designed within this study; a blind test organized by an independent group remains future work.

\paragraph{Effect of the mesh.} The comparisons were repeated with a finer cell (\(12\times12\) elements) and a finer structural mesh (\(6\times4\)), each defect being compared with the defect-free result on the same mesh (Appendix~\ref{secA1}). Every qualitative finding is reproduced. The largest change of the forces at the end of the first leg is 0.92\%, and the loss of backstress leaves them exactly unchanged. S2 still passes the full-history measure (0.75\% and 0.51\%), whereas S1, S3 and the loss of backstress still fail it.

One check, however, does not transfer to the finer mesh. On the X-first path the horizontal force at the end of the path happens to be almost zero there (\(-0.022\) N). Division by this value makes every defect appear tens to hundreds of times larger than the reference. If the difference of each force is divided by the peak value of the same force instead, S2 gives only 0.43--0.52\% and would pass. On the released mesh, where the final forces lie between 12.6 and 43.1 N, the check is well conditioned. Any future version of the scorer should nevertheless prescribe a lower limit for this scale; contract 1.0 has not been changed.
\begin{table}[tb]\caption{Strip, layout L1: discrepancies in percent and verdicts at 1\% (P pass, F fail). Each entry gives the X-first path, then the Y-first path. First leg, End, History: the three checks defined in the text; the largest discrepancy among the compared quantities is listed. Released: verdict of the scorer, which assesses both the histories and the final values. S1: backstress rate \(H_k\dot{\bm\varepsilon}^p\) instead of \(\tfrac23H_k\dot{\bm\varepsilon}^p\). S2: \(\dot\kappa=\dot\gamma\) instead of \(\sqrt{2/3}\,\dot\gamma\), with \(\dot\gamma=\norm{\dot{\bm\varepsilon}^p}\). S3: \(H_i\) and \(H_k\) exchanged. S4: legitimate variant, not counted as a defect. \(\sim\)0: below \(10^{-4}\)\%.}\label{tab:fstrip}\centering\footnotesize\setlength{\tabcolsep}{3pt}
\begin{tabular}{@{}llllll@{}}\toprule ID & Seeded change & First leg & End & History & Released\\\midrule
\fstriprows\bottomrule\end{tabular}\end{table}
\begin{table}[tb]\caption{Test with recorded predictions, on strip layout L2 with the unchanged scorer. Columns as in Table~\ref{tab:fstrip}. P0: defect-free control. P1: backstress set to zero at material points that respond elastically (new defect). P2: the defect S2. The predictions are given in the file \texttt{prediction\_test/PREDICTIONS.md}. These six runs are not part of the 29 submissions of the fault study.}\label{tab:fpros}\centering\footnotesize\setlength{\tabcolsep}{3pt}
\begin{tabular}{@{}llllll@{}}\toprule ID & Change & First leg & End & History & Released\\\midrule
\fprosrows\bottomrule\end{tabular}\end{table}

\subsection{Cantilever: design quality and derivative checks}\label{sec:fcant}
Four defects were introduced into the calculation of the derivative of the work \(J\) described in Sect.~\ref{sec:design}:
\begin{itemize}
\item G1: the filter matrix \(W\) is used in place of its transpose \(W^\top\);
\item G2: the dependence on the internal state is omitted entirely (\(\mu_n=0\)), so that the history of the material is ignored;
\item G3: the derivative corresponds to a rectangle rule for the work instead of the trapezoidal rule;
\item G4: only the part of \(\mu_n\) that belongs to the backstress is omitted.
\end{itemize}
Each defective derivative was assessed directly in the derivative test (G1--G4). This test uses the prescribed distribution of Sect.~\ref{sec:design}. The same defective program was also used to drive a complete optimization from the uniform design, and the resulting design was scored for its work \(J\) (D2--D5, in the same order). The submission D1 is the uniform starting design.

\paragraph{Derivative test.} Table~\ref{tab:fgrad} compares two checks of the submitted derivatives \(g\). The simpler one, called \emph{coarse}, uses a single centred difference with the largest perturbation, \(h=2\times10^{-3}\). The released check, called \emph{ladder}, uses the smallest of six perturbation sizes and in addition requires the slope of 2 explained in Sect.~\ref{sec:design}. Both checks detected all four defects. The coarse check found discrepancies of 2.64--78.7\%, and the ladder revealed no defect that the coarse check had missed.

The advantage of the ladder lies in the quality of its reference. On the standard grid the coarse difference and the correct derivative differ by up to 0.81\% of the former, which leaves a margin of only 0.19\% at a tolerance of 1\%. On the small grid they differ by up to 5.7\%, so that a check based on the coarse difference would reject the correct program. The uncertainty of the ladder on the standard grid is below \(3\times10^{-8}\), and its slopes show whether the perturbation changes the set of yielding points. The ladder can therefore measure an error of a few tenths of a per cent, which the coarse difference cannot separate from its own inaccuracy, although such an error would still pass at 1\%. The largest discrepancy of each of the four defects exceeds 1\%, so that the ladder did not detect more defects here.

\paragraph{Design test.} Three of the four optimizations with a defective derivative (D2, D4, D5) reached feasible designs whose work \(J\) falls 0.08--0.45\% short of the best-known value \(J_*\), and these designs passed. The verdicts are correct. The design test asks whether the submitted design performs nearly as much work as the best one known, and these designs do. The optimization method limits the change per update and tolerates moderate errors in the derivative. Whether the derivative is correct is a different question, which only the derivative test answers: it fails the corresponding submissions G1, G3 and G4. The two remaining submissions failed the design test. Ignoring the history altogether (D3) left the design 20.4\% short of \(J_*\), and the uniform starting design (D1) was 73.2\% short.

\paragraph{Influence of the best-known design.} The development and the released versions of the design test differ in two respects: the reference value \(J_*\) was raised from the result of a short search to that of the long search (Sect.~\ref{sec:design}), and the optimizations with defective derivatives were repeated with the same long search. To separate the two effects, identical stored designs were scored against both reference values (Table~\ref{tab:fbase}).
\begin{itemize}
\item \emph{Changing the reference alone} turns every short search into a failure. This includes the defect-free search with twelve updates, which falls 14.53\% short, and the three searches with defective derivatives that had passed before (11.97--14.03\% short). These failures result from stopping the search early and not from the defects.
\item \emph{Lengthening the search as well} leaves the defect-free design only 0.008\% short of \(J_*\), and the three designs obtained with defective derivatives pass again.
\end{itemize}
The stronger reference thus raises the standard that a design must meet, but it does not enable the design test to detect errors in the derivative that the optimization absorbs. The value \(J_*\) itself remains provisional, since the last stage of the search still raised the work by 1.16\% on the small grid.
\begin{table}[tb]\caption{Defects in the derivative of the work \(J\), standard grid: discrepancies in percent and verdicts at 1\%. Coarse: \(|g^\top d-D_h|/|D_h|\) with a single perturbation size \(h=2\times10^{-3}\), largest value over the three directions. Ladder: the same discrepancy for the smallest \(h\), listed for each direction. Released: verdict of the scorer, which also requires slopes between 1.8 and 2.2. \(g\) is the submitted derivative and \(D_h\) the centred difference. \(\sim\)0: below \(10^{-4}\)\%.}\label{tab:fgrad}\centering\small
\begin{tabularx}{\linewidth}{@{}lYlll@{}}\toprule ID & Seeded change & Coarse & Ladder, directions 1/2/3 & Released\\\midrule
\fgradrows\bottomrule\end{tabularx}\end{table}
\begin{table}[tb]\caption{Identical stored designs scored against the former and the present reference: shortfall in percent and verdict at 1\%. Search: Dev., short searches of the development version (standard grid unless marked small); 12-upd., searches of the fault study with twelve updates; Cont., searches of the fault study with the five-stage continuation. D0 is the defect-free control. Digest: first eight digits of the SHA-256 checksum of the design, which identifies it uniquely. \(J\): work performed along the loading path (N mm). A shortfall of 0 means that the design reaches or exceeds the reference; \(\sim\)0: below \(10^{-4}\)\%.}\label{tab:fbase}\centering\small
\begin{tabular}{@{}lllrll@{}}\toprule Search & Design & Digest & \(J\) & Former reference & Best-known design\\\midrule
\fbaserows\bottomrule\end{tabular}\end{table}

\subsection{Deposited wall: thermal and mechanical outputs}\label{sec:fwall}
Four defects were introduced into the wall calculation, two in the heat balance and two in the mechanics:
\begin{itemize}
\item W1: newly deposited material receives the temperature of the nodes to which it is attached instead of ambient temperature;
\item W2: material is activated when the centre of the heat source reaches it instead of when the front of the source does;
\item W3: annealing is omitted, so that hot material retains its plastic strain;
\item W4: new material is stress-free in the undeformed configuration instead of the configuration in which it is deposited, which violates Eq.~\eqref{eq:birthstate}.
\end{itemize}
A qualified reference exists only for the probe temperatures. For the released tip deflection, Table~\ref{tab:fwe} therefore reports the change relative to the defect-free calculation, and the scorer withholds the mechanical verdict for every wall submission.

\paragraph{Defects in the heat balance.} W1 and W2 changed the temperature histories at the probes by 4.38\% and 27.56\% and failed the thermal track. They moved the released tip by only 0.13\% and 0.50\%. Both are therefore endpoint-blind in the sense of Sect.~\ref{sec:intro}: a comparison of the final deflection at the same tolerance of 1\% would not have revealed them.

\paragraph{Omitted annealing.} The two mechanical defects left the temperatures unchanged, as the one-way coupling requires, and therefore passed the thermal track. The omission of annealing (W3) nevertheless raised the computed tip deflection by 14.1\%. On finer meshes the change is 17.1--18.0\%, and with the refined time step it is 16.9\% on the base mesh and 22.4\% on the next finer one (Appendix~\ref{secA1}). For comparison, the largest change of the defect-free tip deflection is 1.2\% when the mesh is refined and 2.5\% when the time step is refined. The effect of the defect is therefore not a discretization artefact. The error of either calculation relative to a qualified mechanical reference remains unknown, because no such reference exists.

\paragraph{Wrong birth configuration, masked by annealing.} W4 moved the released tip by only 0.03\%. The reason is that a correct rule elsewhere in the model removes almost all of the error. On the base mesh every integration point of both layers exceeds the annealing temperature \(T_a\) at some mechanical update, and the annealing rule of Eq.~\eqref{eq:anneal} then replaces the stored strain, including its incorrect initial value. The small remaining change originates before the first annealing, when the incorrect strain still acts on the surrounding metal.

This explanation was tested by introducing both defects together. When annealing is omitted, the wrong birth configuration moves the tip by a further 3.6\% relative to W3 alone. The defect is thus real, and annealing masks it. On the next finer mesh, where 99.9\% of the points in the first layer and all points in the second exceed \(T_a\), the corresponding changes are 0.01\% with annealing and 1.6\% without it.

The observation has a practical consequence. In a problem in which all deposited material is annealed, the temperatures cannot verify the birth configuration, and the released deflection hardly depends on it. This rule requires a separate test, for example one in which part of the deposited material remains below \(T_a\), or a comparison of the stresses before the first annealing.

\subsection{Elastic square: a smooth, history-independent control}\label{sec:felastic}
Four defects were introduced into the elastic square with the strong modulus field and \(n=32\):
\begin{itemize}
\item E1: the modulus of an element is evaluated at its centre instead of being averaged over its corners as prescribed;
\item E2: the body force is integrated with the shape functions (consistent load vector) instead of being concentrated at the nodes as prescribed;
\item E3: the terms of the body force that contain the derivatives of the modulus are omitted;
\item E4: the iterative solution of the linear equations is stopped too early, at a relative residual of \(10^{-4}\).
\end{itemize}

\paragraph{What the two tracks report.} E3 solves a different physical problem and failed both tracks, with discrepancies of about 27\%. E1, E2 and E4 behaved differently: they passed the continuum track and failed the closed track, in each case because the submitted displacements do not satisfy the prescribed discrete equations to the required residual of \(10^{-8}\) (Table~\ref{tab:fwe}). E1 and E2 are legitimate ways of discretizing the continuum problem. They are counted as defects only because they are not the discretization that was prescribed. E4 leaves an algebraic error that is too small to affect the accuracy of the result noticeably but shows that the equations were not solved as specified.

\paragraph{Failures without a defect.} The converse also occurs. The prescribed bilinear discretization on the strong field at \(n=8\) passes the closed track and misses the continuum tolerance by a factor of 6.7 (Table~\ref{tab:elastic}), and linear DOLFINx elements fail the continuum track on the coarsest meshes (Table~\ref{tab:fenicsx}). A failure on the continuum track is thus a statement about the accuracy of a result and not, by itself, evidence of an incorrect implementation.
\begin{table}[tb]\caption{Wall and elastic square: discrepancies in percent and verdicts at 1\% (P pass, F fail, W withheld). Wall (W0--W4): change of the released tip deflection relative to the defect-free calculation, result on the thermal track and verdict on the mechanical track. Elastic square (E0--E4; strong field, \(n=32\)): results on the continuum and the closed track. \(^r\): failed because the discrete equations are not satisfied to \(10^{-8}\). \(\sim\)0: below \(10^{-4}\)\%; 0: exactly zero.}\label{tab:fwe}\centering\small
\begin{tabularx}{\linewidth}{@{}lYlll@{}}\toprule ID & Seeded change & Tip (\%) & Thermal / continuum & Mechanical / closed\\\midrule
\fwerows\bottomrule\end{tabularx}\end{table}
\begin{figure}[tb]\centering\includegraphics[width=\linewidth]{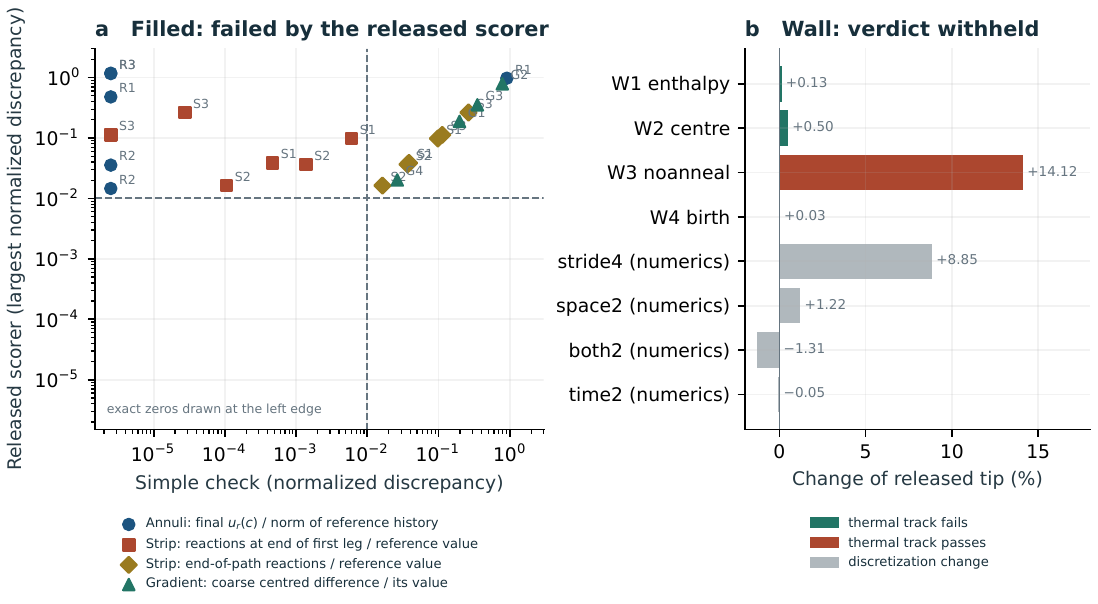}
\caption{Simple checks compared with the released scorer. (a)~Each marker compares one simple check with the released scorer for one defective submission of the annuli, the strip or the derivative test. The six strip submissions appear twice, once for each of two simple checks, which gives 22 markers for 16 submissions. Abscissa: discrepancy found by the simple check, the largest one where several values are compared. Ordinate: largest discrepancy found by the released scorer. Dashed lines mark the tolerance of 1\%; markers in the upper left region are defects that the simple check misses and the scorer detects. Exact zeros and values below \(2.5\times10^{-6}\) are drawn at the edge. The simple checks are the final exterior displacement (annuli), the forces at the end of the first leg or of the path (strip) and a single centred difference with \(h=2\times10^{-3}\) (derivative), each normalized as in Tables~\ref{tab:fannuli}, \ref{tab:fstrip} and~\ref{tab:fgrad}. (b)~Change of the released tip deflection of the wall caused by each defect and, in grey, by the four other numerical settings of Table~\ref{tab:wall}. The mechanical verdict is withheld for all of them.}\label{fig:faults}\end{figure}

\subsection{Summary: what each check can and cannot detect}\label{sec:fsummary}
Table~\ref{tab:fsummary} summarizes the fault study. In every problem, a check that an analyst might reasonably choose missed at least one error that another check revealed. The two mechanical defects of the wall (W3, W4) are an exception. The thermal track passes them and the mechanical verdict is withheld, so that they appear only as changes of the computed deflection relative to the defect-free run. In each case the reason lies in the mechanics of the problem or in the question that the check asks, and not in numerical inaccuracy. Three patterns can be distinguished.
\begin{enumerate}
\item \emph{The observable does not depend on the error.} The final displacement of the annuli, the first leg of the strip, the temperatures of the wall (W3, W4) and its released deflection (W1, W2) are unaffected, or almost unaffected, by the defects concerned.
\item \emph{The observable depends on the error, but the comparison conceals it.} In the strip, the peak forces dominate the history norm; in the wall, annealing removes most of the effect of the wrong initial strain before the deflection is measured.
\item \emph{The check answers a different question.} The design test assesses the design and not the derivative, and the continuum track assesses accuracy and not conformity with a prescribed discretization.
\end{enumerate}
The table describes this experiment. It does not estimate how often each check would detect errors in general.
\begin{table}[tb]\caption{Summary of the fault study. Each row names a check that missed seeded errors, the check that detected them and the mechanism behind the miss. Percentages are normalized discrepancies from Sects.~\ref{sec:fannuli}--\ref{sec:felastic}.}\label{tab:fsummary}\centering\footnotesize
\begin{tabularx}{\linewidth}{@{}lYYY@{}}\toprule Problem & Check that missed & Check that detected & Mechanism\\\midrule
Annuli & Final exterior displacement: exact in 5 of 6 defective runs & Pressure, gap and displacement histories (6 of 6); sign and complementarity conditions (4 of 6) & Reversible response; the history ends with the interface open\\
Strip & Reactions at the end of the first monotonic leg: largest change 0.60\% & End-of-path reactions (all three defects, both paths) & On a proportional path the response depends on \(H_i+H_k\) only\\
Strip & Full-history norm: S2 changes it by 0.41\% and 0.39\% & End-of-path reactions (3.67\%, 1.63\%) & Peak reactions dominate the history norm\\
Cantilever & Design quality: D2, D4, D5 within 0.5\% of the best-known design & Derivative check (G1, G3, G4) & The optimizer tolerates moderate gradient errors\\
Wall & Thermal track: W3 and W4 leave the temperatures unchanged & None; the mechanical verdict is withheld & One-way coupling; no qualified mechanical reference\\
Wall & Released tip: W1 and W2 change it by 0.13\% and 0.50\% & Thermal track (4.38\%, 27.56\%) & The deflection responds only weakly to these changes of the temperatures\\
Wall & Released tip: W4 changes it by 0.03\% & None; the change becomes visible when annealing is omitted as well (3.6\%) & Annealing removes almost all of the wrong birth strain\\
Elastic square & Continuum track: E1, E2, E4 pass & Closed-track residual check & E1 and E2 are other valid discretizations; the algebraic error of E4 is small\\\bottomrule
\end{tabularx}\end{table}

\section{Discussion and conclusions}\label{sec:end}
\subsection{Reproducibility}
\paragraph{Contents of the release.} The release contains the input data of all cases, a description of the output format that does not depend on a particular solver, the programs that generate the references, the scorer, the defective programs of the fault study, and the raw records behind every table and figure. The records of our solvers state the software versions, the number of threads, the device, whether the solver completed, and the elapsed time; those of the quadratic-triangle and DOLFINx programs contain only some of these entries.

\paragraph{Computing environments.} The calculations were made on three kinds of computers, and no result was computed on a GPU.
\begin{itemize}
\item \emph{All runs reported in the tables and figures, except those named below}: a Dell Pro Max 16 Plus laptop computer with an Intel Core Ultra 9 285HX processor (24 cores) and 32 GB of memory under Windows 11 (build 26200), with Python 3.12.10, NumPy 2.3.5, SciPy 1.17.0, PyTorch 2.15.0 on CPU and scikit-fem 12.0.2.
\item \emph{DOLFINx programs}: the Windows desktop computer described in Sect.~\ref{sec:fenicsx}.
\item \emph{References and first run of the test with recorded predictions}: Linux x86-64 machines. The references were computed first and were not changed afterwards.
\item \emph{Seven of the refined strip calculations of Appendix~\ref{secA1} and the highest wall temperatures over all time steps}: also Linux.
\end{itemize}
Apart from the DOLFINx runs and these seven calculations, everything had been computed earlier under Linux as well, which provides a check across platforms. The earlier records and the comparison are part of the release. All 161 verdicts were identical. The largest relative differences between the two sets of results were \(8\times10^{-9}\) for the forces of the strip, \(7\times10^{-16}\) for the temperatures of the wall, \(2.3\times10^{-7}\) for its released deflection and \(2.9\times10^{-7}\) for an optimized design. This comparison shows that the results do not depend on which of the two platforms was used. It is not an independent reproduction, because the programs and the author were the same. No verdict depends on the elapsed time.

\paragraph{Reproducing the tables and figures.} All tables and figures can be regenerated from the archived records without solving any equation. The following commands are run from the main folder of the release.
\begin{itemize}\raggedright
\item \texttt{python scripts/figure\_data.py} regenerates all tables and data graphs, the mesh figures and the plotted values.
\item \texttt{python scripts/check\_tables.py} recomputes every entry of the result tables and every plotted value from the raw records, with formulas that are programmed separately from the scripts that wrote them.
\end{itemize}
The command \texttt{python reproduce.py run} repeats all solver calculations in a separate folder and compares the new records, verdicts and table entries with those of the release. As a check of repeatability, a suite of six cases was repeated with two threads and a standard suite of 18 entries with one thread. On its designated track, every repeated entry received the same verdict as the corresponding main run: the four short design searches failed against the best-known design, as in Table~\ref{tab:design}, and all other entries passed.

\paragraph{Use with another program.} A reader who wishes to test another program can begin with the contact pressure of the annuli, which requires only a contact element. For the strip, the final displacement is prescribed, and agreement of both force histories on both paths tests the treatment of the plastic state. For the derivative, the recorded forward perturbations can be used with any method of differentiation. For the wall, the release includes the temperature field and the set of active elements at every thermal step of the base case, so that activation, annealing and release can be tested without first programming a moving heat source.

\subsection{Limitations}
The results are subject to six limitations.
\begin{enumerate}
\item \emph{Common origin of the programs.} Where a reference rests on the agreement of two programs, both were developed within this project for the same specification. Their agreement cannot exclude an error in the specification itself.
\item \emph{No external participant.} The DOLFINx programs show that the two problems with exact solutions can be scored across implementations, but the scripts were developed for this study. No program that is maintained and run by another group has been scored.
\item \emph{Choice of defects.} The defects were chosen, and the test with recorded predictions was designed, within this study. Neither is a blind test, and no count in this paper estimates how often a check detects errors in general.
\item \emph{Sampling and scales.} Histories recorded at a limited number of stations cannot reveal a discrepancy confined to the interval between two stations. The separate assessment of the final values addresses the case exposed by S2 but not errors at intermediate stations where the reference is small, and its scale becomes unsuitable on discretizations on which a final force nearly vanishes (Appendix~\ref{secA1}).
\item \emph{Limited scope of some references.} The released strip is far from its continuum limit, so that its forces certify a discrete calculation and not the response of a material. The reference design is the best one known, and on the small grid its work \(J\) still rose by 1.16\% in the last stage of the search. The derivative is examined along three directions only.
\item \emph{No reference for the mechanics of the wall.} Omitting annealing changed the released tip deflection by 14.1\% relative to the defect-free calculation. The mesh study indicates the discretization error of one implementation, but the error of either calculation relative to an independent one cannot be stated.
\end{enumerate}

\subsection{Conclusions}
This paper asked which observables reveal implementation errors in history-dependent solid mechanics. The experiments show that the answer depends on the mechanics of the problem: agreement of a final quantity with its reference is not sufficient evidence that a program is correct, and a benchmark must state what each of its references can certify. Within the limitations above, the results support the following specific conclusions.
\begin{itemize}
\item \emph{Contact.} When the response is reversible and the history ends with an open interface, the final displacement verifies only the final contact state. The histories of pressure and gap detected every contact defect. The conditions on the signs of pressure and gap detected four of the six defective submissions without any reference solution.
\item \emph{Plastic memory.} The forces at the end of the first loading segment could not distinguish isotropic from kinematic hardening when the sum of the two moduli was preserved, whereas the forces at the end of the path could. A norm over the full history concealed a wrong hardening rate, which became visible when the final forces were assessed separately. A test with recorded predictions on a second microstructure gave the same result for this defect. Observables must therefore be chosen together with the loading path and the scale by which they are normalized.
\item \emph{Design and derivative.} The quality of an optimized design and the correctness of the derivative that produced it are separate questions. Errors in the derivative that the optimization absorbed were visible only to a direct test of the derivative.
\item \emph{Coupled processes.} A reference for the temperatures cannot support a verdict on the deformation. Where no mechanical reference exists, the verdict should be withheld. Moreover, a correct rule can hide an error in another one: annealing removed almost all of the effect of an incorrect birth configuration, so that the released deflection did not reveal it.
\item \emph{Control.} For the smooth elastic problem, comparison with the prescribed discrete system tests conformity with a specification, whereas comparison with the exact solution tests accuracy. The two verdicts can differ, and both can be correct.
\end{itemize}

\subsection{Toward a community reference suite}\label{sec:future}
The longer-term aim is a community reference suite for history-dependent solid mechanics, that is, a set of problems whose references, tolerances and verdict rules are agreed by more than one group. MechVerdict 1.0 is a first example of the format and not yet that suite. Four steps would contribute most.
\begin{enumerate}
\item \emph{An independently maintained nonlinear program.} A program developed and run by another group for the strip or the annuli would test the specifications as well as the implementations.
\item \emph{A reference for the mechanics of the wall.} This requires a second, independently written calculation of birth, annealing and release. The mesh study of Appendix~\ref{secA1} supplies the information on discretization error for one implementation.
\item \emph{A blind comparison.} The references for new cases would be withheld until all submissions have been received, as in the Sandia Fracture Challenges \cite{Boyce2014SFC}. Concealed references make it more difficult to adjust a program to the expected answer and test verification on unseen cases; validation of physical predictions would additionally require experimental evidence.
\item \emph{Governance.} Released cases and scoring rules should carry version numbers and a public record of changes, a released case should not be altered by a later revision of the scoring rules, releases should be archived with persistent identifiers, and several institutions should share the maintenance.
\end{enumerate}
Wider classes of problems and a possible involvement of standards bodies are later steps.

\backmatter
\bmhead{Acknowledgements} The author thanks Texas State University for providing the computational resources used in this work, and OpenAI for in-kind support in the form of academic access to ChatGPT.
\bmhead{Funding} This work received no external funding.
\bmhead{Competing interests} OpenAI provided the author with academic access to ChatGPT, which was used in this work. The author declares no other competing interests.
\bmhead{Use of AI tools} GPT-6.2 Astra and GPT-6.3 Astra (OpenAI) and Claude Opus 5.5 and Claude Opus 5.6 (Anthropic) were used to develop and check the reference problems and the code, including the separately written programs that are compared with each other, and to assist in drafting and revising the manuscript. The author reviewed and edited the output and takes full responsibility for the content of this work.
\bmhead{Author contributions} S.D. is the sole author: conceptualization, methodology, software, validation, formal analysis, investigation, data curation, writing (original draft, review and editing), visualization.
\bmhead{Code and data availability} MechVerdict 1.0 contains the solvers, the scorer, the input files, the references, the raw records and the scripts that produce every result table and data graph of this paper. It is archived on Zenodo\ifx\zenodoDOI\empty\else\ (\href{https://doi.org/\zenodoDOI}{https://doi.org/\zenodoDOI})\fi. The code is available under the MIT license and the data under the Creative Commons Attribution 4.0 International license.
\begin{appendices}
\section{Supplementary mesh study}\label{secA1}
The meshes of the released problems are deliberately coarse, so that every case can be repeated quickly. This appendix examines how the results of the wall and the strip change when the discretization is refined, following the usual approach of estimating the discretization error from systematic grid refinement \cite{Eca2014}. It addresses two questions: how far the released results are from a converged solution, and whether the conclusions of the fault study depend on the coarse meshes.

The study is a supplement. It is not part of the scoring rules and changes no released case or reference. The refined variants were generated from the released cases by changing only the discretization parameters, and they were run with the released solvers. At the original resolution the study reproduces the reported quantities of the released wall records and of the strip controls bit for bit. All strip calculations use the 64 increments of the released case. In seven refined calculations the Newton iteration did not converge with full steps, and the path was repeated with a line search; no increment was divided.

\paragraph{Wall.} The element edge is \(h=1/r\) mm at refinement level \(r\) (Table~\ref{tab:swall}). Level 1 is the released mesh, and level 4 has 39\,680 elements and \(1.3\times10^5\) displacement unknowns. The table lists the released tip deflection for the defect-free calculation (W0) and for the calculation without annealing (W3).

\emph{Influence of the mesh.} The tip deflection changes by \(+1.22\%\), \(-0.58\%\) and \(+0.12\%\) over the three refinements. Because these changes alternate in sign, no order of convergence can be assigned, and no extrapolation is made. The three finest meshes agree within 0.6\%, and the value on the released mesh is 0.7\% below that at level 4.

\emph{Influence of the time step.} The time step has the larger influence. Refining it as in time2 (Sect.~\ref{sec:wall}) changes the tip deflection by \(-0.05\%\) at level 1 but by \(-2.50\%\) at level 2. In the base time step the source advances by 1 mm, which corresponds to one element at level 1 and to two at level 2. A likely reason for the difference is that the finer mesh resolves this stepwise motion, which the coarse mesh smooths; this has not been tested. The tip deflection is therefore a well-defined result of the stated discretization, but it is not converged in time.

\emph{Influence of the defect.} The effect of omitting annealing is stable by comparison. Relative to W0 at the same level, W3 changes the tip deflection by \(+14.1\), \(+17.1\), \(+18.0\) and \(+17.7\%\) on the four meshes, and by \(+16.9\%\) and \(+22.4\%\) with the refined time step at levels 1 and 2. The conclusion of Sect.~\ref{sec:fwall} does not depend on the mesh.

\emph{Other quantities.} The largest observed temperature at \(P_1\) settles with refinement of the mesh (1516.3, 1462.1, 1458.7 and 1457.6 K), and so does the highest temperature over all time steps (1881.7, 1821.6, 1818.7 and 1818.1 K). The latter depends on the time step, as shown in Sect.~\ref{sec:wall}. The largest equivalent plastic strain of the defect-free wall at the end of the calculation grows from 0.005 to 0.034 over the four levels, which indicates a local concentration. This quantity is not converged and is not used in this paper.

\emph{Solution of the equations.} The linear systems of the mechanical equations were solved with SuperLU (SciPy) at levels 1 and 2 and with MKL PARDISO at levels 3 and 4, where the largest calculation required 4.7 GB of memory under Linux; the heat equation was solved with conjugate gradients. At levels 1 and 2 the two solvers gave the same tip deflection to a relative difference below \(10^{-13}\). The line search of Sect.~\ref{sec:wall} was needed in 7, 8 and 11 of the 61 mechanical steps of the defect-free calculation at levels 2, 3 and 4.
\begin{table}[h]\caption{Refinement of the wall. \(r\): refinement level. \(h\): element edge (mm). Unknowns: free displacement components of the completed wall before release. W0 tip and W3 tip: released tip deflection in mm for the defect-free calculation and for the calculation without annealing; the column \(\Delta t/2\) to the right of each gives the same quantity with the refined time step. W3 change: change of the W3 tip relative to the W0 tip at the same level (\%). \(T_{\rm obs}(P_1)\): highest temperature at \(P_1\) among the 22 observation times (K). Dashes: not computed.}\label{tab:swall}\centering\footnotesize\setlength{\tabcolsep}{4pt}
\begin{tabular}{@{}rrrrrrrrrr@{}}\toprule \(r\) & \(h\) & Elements & Unknowns & W0 tip & \(\Delta t/2\) & W3 tip & \(\Delta t/2\) & W3 change & \(T_{\rm obs}(P_1)\)\\\midrule
\swallrows\bottomrule\end{tabular}\end{table}

\paragraph{Strip.} The strip has two meshes, which were refined separately: the mesh of the micro cell and the structural (macro) mesh (Table~\ref{tab:sstrip}).

\emph{Refinement of the cell.} The number of elements per side of the cell was raised from 6 to 12 and 24. Because an element is assigned to an inclusion according to the position of its centre, refinement also changes the represented microstructure: the area fraction of the inclusions changes from 0.2222 to 0.2153. The forces change substantially. On the X-first path the peak horizontal force falls from 391.9 to 340.0 and 304.1 N, and the work rises by 6.9\% and 8.5\% per refinement. The horizontal force at the end of the path, a small remainder after the reversal, falls from 20.80 to 7.28 and \(-1.37\) N. The changes do not yet decrease in a regular manner, and no order of convergence or extrapolated value is reported.

\emph{Refinement of the structural mesh.} With the \(6\times6\) cell, refinement of the structural mesh is better behaved. The peak horizontal force changes by 3.3\% and then by 1.3\%, and the final horizontal force from 20.80 to 14.26 and 12.08 N.

The released strip is therefore far from its continuum limit, as stated in Sect.~\ref{sec:strip}, and its reference certifies the discrete calculation only.
\begin{table}[h]\caption{Refinement of the strip, layout L1, defect-free calculations. Cell: elements per side of the micro cell. Macro: elements of the structural mesh. Fraction: area fraction of the inclusions as represented by the mesh (exact circles: 0.2262). \(F_x\) end, \(F_y\) end: forces on the right edge at the end of the path; \(\max|F_x|\), \(\max|F_y|\): peak forces (all in N). \(W_{\rm obs}\): work in N mm.}\label{tab:sstrip}\centering\footnotesize\setlength{\tabcolsep}{4pt}
\begin{tabular}{@{}lrlrrrrrr@{}}\toprule Path & Cell & Macro & Fraction & \(F_x\) end & \(F_y\) end & \(\max|F_x|\) & \(\max|F_y|\) & \(W_{\rm obs}\)\\\midrule
\sstriprows\bottomrule\end{tabular}\end{table}

\emph{Influence on the fault study.} Table~\ref{tab:ssig} repeats the checks of Table~\ref{tab:fstrip} on the released and on a refined discretization, each defect being compared with the defect-free calculation on the same discretization. In absolute terms the changes of the final forces are similar on both. For S2 the final horizontal force changes by 0.70--0.76 N on the released and 0.86--0.98 N on the refined discretization, and the final vertical force by 0.13--0.15 N on both. Every qualitative finding of Sect.~\ref{sec:fstrip} persists, except that the scale for the final values becomes unsuitable where a final force is almost zero, as discussed there.
\begin{table}[h]\caption{Effect of the strip defects on the released and on a refined discretization, layout L1: discrepancies in percent relative to the defect-free calculation on the same discretization. Leg: forces at the end of the first leg. End: forces at the end of the path, divided by their reference values there; an entry \(n\times\) means \(n\) times the reference value. End/peak: the difference of each final force divided by the peak value of the same force. Hist.: full-history measure. \(\bm\beta\) reset: loss of the backstress (defect P1 of Table~\ref{tab:fpros}).}\label{tab:ssig}\centering\footnotesize\setlength{\tabcolsep}{3pt}
\begin{tabular}{@{}llrrrrrrrr@{}}\toprule & & \multicolumn{4}{c}{Released: cell 6, macro \(3\times2\)} & \multicolumn{4}{c}{Refined: cell 12, macro \(6\times4\)}\\
Defect & Path & Leg & End & End/peak & Hist. & Leg & End & End/peak & Hist.\\\midrule
\ssigrows\bottomrule\end{tabular}\end{table}
\end{appendices}

\bibliography{refs}
\end{document}